\documentclass[11pt,letterpaper]{article}
\usepackage[T1]{fontenc}
\usepackage{lmodern}
\usepackage{amsmath,amssymb,amsthm,mathtools}
\usepackage[margin=1in]{geometry}
\usepackage{microtype,booktabs,array,needspace}
\usepackage{listings,textcomp}
\usepackage{tikz}
\lstdefinestyle{verification}{
 language=Python, basicstyle=\ttfamily\fontsize{9}{9.05}\selectfont,
 keywordstyle=\bfseries, commentstyle=\itshape, stringstyle=\ttfamily,
 numbers=none, breaklines=true, breakatwhitespace=false,
 columns=fullflexible, keepspaces=true, showstringspaces=false,
 tabsize=4, aboveskip=0pt, belowskip=0pt,
 upquote=true
}
\usepackage[hidelinks]{hyperref}
\hypersetup{pdftitle={Divisor Sumsets of Squarefree Integers},pdfauthor={Siqi Wu},
 pdfsubject={Representation counts for sums of divisors},
 bookmarksnumbered=true}
\allowdisplaybreaks[1]
\numberwithin{equation}{section}
\newtheorem{theorem}{Theorem}[section]
\newtheorem{proposition}[theorem]{Proposition}
\newtheorem{lemma}[theorem]{Lemma}
\newtheorem{corollary}[theorem]{Corollary}
\theoremstyle{definition}
\newtheorem{definition}[theorem]{Definition}
\newcommand{\D}{\mathcal D}
\newcommand{\Ent}{\mathrm H}
\newcommand{\MI}{\mathrm I}
\newcommand{\E}{\mathbb E}
\newcommand{\Prob}{\mathbb P}
\newcommand{\one}{\mathbf 1}
\DeclareMathOperator{\Var}{Var}
\DeclareMathOperator{\Cov}{Cov}
\newcommand{\sX}{\mathsf X}
\newcommand{\sY}{\mathsf Y}
\newcommand{\sG}{\mathsf G}
\newcommand{\sO}{\mathsf O}
\newcommand{\Rc}{\Lambda} 
\newcommand{\Res}{\mathcal R}
\newcommand{\Hcol}{H_{\mathrm{loc}}}
\newcommand{\mD}{\mathrm D}
\newcommand{\mA}{\mathrm A}
\newcommand{\tr}{\mathsf t}
\newcommand{\cE}{\mathcal E}
\newcommand{\side}{\mathsf J}
\newcommand{\blank}{\varnothing}
\newcommand{\fword}{\mathcal V}
\newcommand{\ind}[1]{\one_{\{#1\}}}
\newcommand{\ls}[1]{\mathcal L_{#1}}
\newcommand{\wdp}[1]{\mathcal W_{#1}}
\newcommand{\sP}{\mathrm P}
\newcommand{\sR}{\mathrm R}
\newcommand{\sA}{\mathrm A}
\newcommand{\Pb}{\Prob_{\mathrm b}}
\newcommand{\Hb}{\Ent_{\mathrm b}}
\DeclareMathOperator{\Law}{Law}

\newcommand{\given}[1]{K^{(#1)}}
\newcommand{\mass}{\operatorname{wt}}

\title{Divisor Sumsets of Squarefree Integers}
\author{Siqi Wu}
\date{}
\begin{document}
\maketitle

\begin{abstract}
Let $\D(N)$ be the set of positive divisors of a squarefree integer
$N$ with $n$ prime factors. We prove that
$|\D(N)+\D(N)|\gg 4^n$, uniformly in the sizes of the primes.
More precisely, if $r(s)$ counts ordered representations of $s$ as
a sum of two divisors, then $\sum_s r(s)^{1+\epsilon}\ll 4^n$ for
some absolute $\epsilon>0$. We obtain the same bounds for weighted sums
with coprime positive integer coefficients prime to $N$.
The proof samples two representations of the same sum and uses two
determinant estimates to recover missing prime factors from partial
lists. A local entropy inequality, verified by rational arithmetic,
bounds the information in these lists.
\end{abstract}

\section{Introduction}\label{sec:intro}

Let $N=p_1\cdots p_n$ be a product of distinct primes and let
$\D(N)=\{d\ge1:d\mid N\}$. We prove that
\begin{equation}\label{eq:sharp-main}
 c\,4^n\le |\D(N)+\D(N)|\le \frac{4^n+2^n}{2}
\end{equation}
for an absolute constant $c>0$. The upper bound counts unordered pairs of the $2^n$
divisors. For the lower bound we ask how many pairs give the same sum as
a uniformly chosen ordered pair.

Call positive integers $\lambda,\mu$ \emph{admissible} for $N$ if
$\gcd(\lambda,\mu)=\gcd(\lambda\mu,N)=1$. Put
\[
 r(s)=r_{N;\lambda,\mu}(s)
 =\bigl|\{(d,e)\in\D(N)^2:\lambda d+\mu e=s\}\bigr|.
\]
Such coefficients arise in Section~\ref{sec:non_flat_case} when we fix the
prime factors of each summand above a cutoff. For example, if $p_1\mid d$
and $p_1\nmid e$, then $d+e=p_1u+e$ with $u=d/p_1$ and $u,e\mid N/p_1$.
All logarithms are to base two. We write $\Ent$ for entropy and $\MI$
for mutual information, both measured in bits.

\begin{theorem}\label{thm:shannon}
Let $X,Y$ be independent uniform divisors of a squarefree integer
$N$ with $n$ prime factors. For admissible $\lambda,\mu$, put
$S=\lambda X+\mu Y$. There are absolute constants $\epsilon_0>0$ and
$C<\infty$ such that
\begin{equation}\label{eq:moment}
 \E\,r(S)^{\epsilon_0}
 =4^{-n}\sum_s r(s)^{1+\epsilon_0}\le C.
\end{equation}
In particular,
\begin{equation}\label{eq:all-shannon}
 \Ent(X,Y\mid S)=\E\log r(S)\le \epsilon_0^{-1}\log C.
\end{equation}
\end{theorem}

Both identities follow since $\Prob(S=s)=4^{-n}r(s)$ and, given $S=s$,
the $r(s)$ representations are equally likely.
Jensen's inequality gives \eqref{eq:all-shannon} from \eqref{eq:moment}.
Thus, on average, the sum leaves only a bounded number of bits of
uncertainty about the pair.

\begin{corollary}\label{thm:main}
For every squarefree $N$ and every admissible pair of coefficients,
\[
 |\lambda\D(N)+\mu\D(N)|\ge C^{-1/\epsilon_0}4^n.
\]
\end{corollary}
\begin{proof}
By \eqref{eq:all-shannon},
$\log|\lambda\D(N)+\mu\D(N)|\ge\Ent(S)
=2n-\Ent(X,Y\mid S)\ge2n-\epsilon_0^{-1}\log C$.
\end{proof}

\paragraph{Related work.}
The sum-product phenomenon suggests that $A=\D(N)$ should have a large
sumset, since its $4^n$ ordered pairs give only $3^n$ products. At each
prime the exponents $0,1,2$ in a product occur in $1,2,1$ ways, so
\[
 E_\times(A)=|\{(a,b,c,d)\in A^4:ab=cd\}|=(1^2+2^2+1^2)^n=6^n.
\]
Solymosi's inequality \cite[Lemma~2.3]{Solymosi} gives
$E_\times(A)\le4\lceil\log|A|\rceil|A+A|^2$, so
$|A+A|\ge6^{n/2}/(2\sqrt n)$ for $n\ge1$.

Letendre \cite[Corollary~1 and Theorem~3(a)]{Letendre} bounds the number
of solutions of $a+b=c$ in $\D(N)$ by $|\D(N)|^{2-0.045072}$ for arbitrary
$N$. For squarefree $N$ and $\lambda=\mu=1$ he proves
$\sum_s r(s)^2\ll7.8784716^n$. The stronger bound $\sum_s r(s)^2\ll4^n$
would imply \eqref{eq:sharp-main} by Cauchy--Schwarz. Our proof leaves the
second moment question open. Theorem~\ref{thm:shannon} gives the order $4^n$
for a moment strictly between the first and the second.

We use the entropy approach of Tao~\cite{TaoEntropy}. In his study
of entropic additive energy, Goh~\cite{Goh} also samples two
representations independently given their sum.

\subsection{The collision distribution}\label{sec:intro-collisions}

Encode $(X,Y)$ by a word $Z\in\Sigma^n$ over $\Sigma=\{\sX,\sY,\sO,\sG\}$, with
\begin{equation}\label{eq:letters}
 Z_i=(\ind{p_i\mid X},\ind{p_i\mid Y}),\qquad
 \sX=(1,0),\quad\sY=(0,1),\quad\sO=(0,0),\quad\sG=(1,1).
\end{equation}
Here $\sX,\sY$ mean that $p_i$ divides only $X$ or only $Y$, respectively.
We use $\sO$ for neither and $\sG$ for $p_i\mid\gcd(X,Y)$.
For a word $z$ write $X(z),Y(z)$ for its divisors and $S(z)=\lambda X(z)+\mu Y(z)$.

\begin{definition}[Collisions and collision distributions]\label{def:collision}
A \emph{collision} is an ordered pair of words $z,z'$ with $S(z)=S(z')$.
It is \emph{diagonal} if $z=z'$. For nonempty $\Omega\subseteq\Sigma^n$ let
$\Omega_s=\{z\in\Omega:S(z)=s\}$. To sample from the \emph{collision
distribution on $\Omega$}, choose $Z$ uniformly from $\Omega$, then $Z'$
uniformly from the fiber $\Omega_{S(Z)}$. Write $(X,Y),(X',Y')$ for their
divisors and $S=S(Z)=S(Z')$ for their common sum.
\end{definition}

Given $S=s$, the two words are independent and uniform on $\Omega_s$.
In particular, they are exchangeable, meaning that $(Z,Z')$ and $(Z',Z)$
have the same distribution.

For the outline take $\lambda=\mu=1$ and suppose the $\log p_i$ are
comparable, meaning $\max_i\log p_i\le C_*\min_i\log p_i$ for a fixed $C_*$.
Let $\Omega=\{z:r(S(z))\ge L\}$ and $\alpha=|\Omega|/4^n$. To prove
\eqref{eq:moment} in this case it suffices to show that $\alpha\le2^{-c_0 n}$
for some fixed $L\ge2$, $c_0>0$ and all large $n$. Indeed, for the uniform
pair in Theorem~\ref{thm:shannon}, $\Prob\{r(S)\ge L\}=\alpha$ and $r(S)\le2^n$,
so $\E\,r(S)^{\epsilon_0}\le L^{\epsilon_0}+2^{\epsilon_0 n}\alpha$.
We can then take any $0<\epsilon_0<c_0$.

If the bound on $\alpha$ fails, take $L\to\infty$ along a sequence with $\alpha=2^{-o(n)}$.
Since each nonempty fiber of $\Omega$ has size at least $L$, sampling a collision
on $\Omega$ gives
\begin{equation}\label{eq:intro-target}
 2n+\log\alpha=\Ent(Z)\le\Ent(Z,Z'),\qquad \Prob(Z=Z')\le1/L .
\end{equation}
Thus $\Ent(Z)=2n-o(n)$ and $\Prob(Z=Z')=o(1)$. To control fluctuations in
the sizes of certain divisors of $N$, we will sample a collision on a subset
$\Omega^*\subseteq\Omega$ where both estimates still hold. We will show that
the two words \emph{together} carry at most $(2-\delta)n$ bits for some
fixed $\delta>0$, a contradiction.

\subsection{The two gcds and the reduced representations}\label{sec:intro-ratio}

The gcds $G=\gcd(X,Y)$ and $G'=\gcd(X',Y')$ can differ, as in $1+3=2+2$.
Put $(X,Y)=G(x,y)$ and $(X',Y')=G'(x',y')$. Write $G/G'=\Gamma/\Gamma'$
in lowest terms. Then
\begin{equation}\label{eq:intro-ratio}
 \Gamma(x+y)=\Gamma'(x'+y').
\end{equation}
We can specify the coefficients $\side=(\Gamma,\Gamma')$ at little cost,
even without knowing $S$. Let $T$ be the product of the primes of $N$
dividing $S$ but not $G$, and define $T'$ similarly. Then
\[
 T=\frac{\gcd(S,N)}G,\qquad T'=\frac{\gcd(S,N)}{G'},\qquad
 \frac{G}{G'}=\frac{T'}T .
\]
For $p_i\mid T$ we have $X\equiv-Y\not\equiv0\pmod{p_i}$. Lemma~\ref{lem:false-primes}
uses these congruences to show that $T$ typically has few prime factors.
Since $T,T'$ determine $\side$, Proposition~\ref{prop:gcd-cost} and exchangeability give
\[
 \Ent(\side)\le\Ent(T,T')\le2\Ent(T)=o(n).
\]

Let $\bar Z,\bar Z'$ be the words of the reduced pairs. Reduction changes
$\sG$ to $\sO$ and leaves the other letters unchanged. The words $Z,\bar Z'$
determine the entire collision since $Z$ gives $S$ and $G'=S/(x'+y')$.
Describing these words one prime at a time gives the bound
\begin{equation}\label{eq:intro-subadd}
 \Ent(Z,Z')=\Ent(Z,\bar Z')\le\sum_i\Ent(Z_i,\bar Z'_i).
\end{equation}
Since $\sum_i(2-\Ent(Z_i))\le2n-\Ent(Z)=o(n)$, most $Z_i$ are nearly
uniform. A uniform $Z_i$ costs two bits. When
$Z_i=\sG$, we have $p_i\mid S$, so $p_i$ divides both $X',Y'$ or neither.
Thus $\bar Z'_i=\sO$. In the other three cases $\bar Z'_i$ has up to
three choices. This gives
$\Ent(Z_i,\bar Z'_i)\le2+\tfrac34\log3\approx3.189$ bits. To bring the
average below two bits by a fixed amount, we use \eqref{eq:intro-ratio}
to recover some letters from the others.

\subsection{Recovery from two partial lists}\label{sec:intro-lists}

Put $\Rc=(x,y,x',y')$ and group the primes by $\Rc_i=(\bar Z_i,\bar Z'_i)$.
Rows refer to the first reduced pair and columns to the second.
Each factor is the product of the primes in its cell, with empty product $1$.
\begin{equation}\label{eq:intro-grid}
 \begin{array}{c|ccc}
    & \sX & \sY & \sO\\ \hline
 \sX & A & B & U\\
 \sY & C & D & V\\
 \sO & U' & V' & \text{neither}
 \end{array}
\end{equation}
The bottom right cell contributes no factors. Row and column products give
\[
 \begin{aligned}
  x&=AP,  &x'&=AP',  &P&=BU,  &P'&=CU',\\
  y&=DR,  &y'&=DR',  &R&=CV,  &R'&=BV'.
 \end{aligned}
\]
Thus $A=\gcd(x,x')$ and $D=\gcd(y,y')$. The reduced equation becomes
\begin{equation}\label{eq:intro-factor-bridge}
 A(\Gamma P-\Gamma'P')=D(\Gamma'R'-\Gamma R).
\end{equation}
A prime dividing $S$ divides both $X,Y$ or neither, and similarly for
$X',Y'$. By squarefreeness it divides no reduced entry.
In particular $\Gamma\Gamma'$ is coprime to $xyx'y'$.

\paragraph{Recovery of $(P,P')$ given $\side,D$.}
We specify $D$ in full. It is the product of all primes where both letters
are $\sY$. Taking $d=D$ in Section~\ref{sec:intro-collisions} gives
$X\equiv X'\pmod D$. Cancelling the common factor $A\gcd(G,G')$, which
is coprime to $D$, gives $\Gamma P\equiv\Gamma'P'\pmod D$.

Can we give just some of the prime factors of $P,P'$?
Suppose $P,P'\le M$ and we give only divisors $Q\mid P$, $Q'\mid P'$.
If two collisions with the same $\side,D,Q,Q'$ give distinct pairs
$(P_1,P'_1),(P_2,P'_2)$ within these bounds, their determinant satisfies
\[
 H_1:=P_1P'_2-P_2P'_1,\qquad DQQ'\mid H_1,\qquad 0<|H_1|<M^2.
\]
Indeed, eliminating $\Gamma'$ gives $D\mid H_1$ since $\gcd(\Gamma,D)=1$.
The factors $D,Q,Q'$ are pairwise coprime, and $H_1\ne0$ since the fractions
$P_j/P'_j$ are in lowest terms.
Hence $Q,Q'$ suffice for recovery whenever $QQ'\ge M^2/D$.
To record $Q,Q'$, label their prime factors by $\sP,\sP'$, respectively.

\begin{definition}[Factor words and partial lists]\label{def:partial-list}
Let $\mathcal A$ be a finite alphabet with $\blank\notin\mathcal A$ and
let $(F_a)_{a\in\mathcal A}$ be pairwise coprime divisors of $N$.
Their \emph{factor word} $\fword=(\fword_i)_{i=1}^n$
has $\fword_i=a$ if $p_i\mid F_a$ and $\fword_i=\blank$ if $p_i$ divides none
of the factors. A \emph{partial list} of $\fword$ is a word $\mathcal L$
obtained by replacing any number of letters by blanks, so
$\mathcal L_i\in\{\blank,\fword_i\}$ for each $i$.
\end{definition}

Write $\wdp1$ for the factor word of $(P,P')$ with labels $\sP,\sP'$
and $\wdp2$ for that of $(A,R,R')$ with labels $\sA,\sR,\sR'$.
List~$j$ is a partial list $\ls j=(\ls{j,i})_{i=1}^n$ of $\wdp j=(\wdp{j,i})_{i=1}^n$.
On List~1, $Q$ and $Q'$ are the products of the primes labelled
$\sP$ and $\sP'$, respectively.

For $N=2\cdot3\cdot5\cdot7\cdot11$, consider the collision $22+21=10+33$.
We have $G=G'=1$ and
\[
 (x,x')=A(P,P')=2(11,5),\qquad (y,y')=D(R,R')=3(7,11).
\]
The prime $11$ has different labels in the two words. In the last row we omit the letter at $7$.
\[
 \begin{array}{c|ccccc}
   p_i&2&3&5&7&11\\ \hline
   \wdp1&\blank&\blank&\sP'&\blank&\sP\\
   \wdp2&\sA&\blank&\blank&\sR&\sR'\\
   \ls2&\sA&\blank&\blank&\blank&\sR'
 \end{array}
\]

\paragraph{Recovery of $(A,R,R')$ given $\side,D,P,P'$.}
We now know $k=(\Gamma P-\Gamma'P')/D$, so $\Gamma'R'=\Gamma R+kA$.
In the example, $k=(11-5)/3=2$ and List~2 tells us that $2\mid A$ and
$11\mid R'$. Suppose we also know $A\le2$ and $R\le11$. Then $A=2$, so
$R=R'-2A\equiv-4\pmod{11}$. This forces $R=7$, even though the entry at
$7$ is blank, and hence $R'=11$.

In general, $A/R$ determines $A,R$ by coprimality, and then the equation
determines $R'$. For two collisions with the same $\side,k$ and distinct triples, eliminating $k$ gives
\[
 H_2:=A_1R_2-A_2R_1\ne0,\qquad
 \Gamma H_2=\Gamma'(A_1R'_2-A_2R'_1).
\]
If both triples agree with List~2, every prime labelled $\sA$ or $\sR$
divides $H_2$. A prime labelled $\sR'$ divides $\Gamma H_2$ and is coprime
to $\Gamma$. Thus the product of the primes on List~2 divides $H_2$.
In our example two triples satisfying the stated bounds would give
$22\mid H_2$ but $0<|H_2|<2\cdot11$.

\paragraph{The required list weights.}
Let $\mass(\ls j)$ be the sum of $\log p_i$ over its nonblank entries.
In particular, $\mass(\ls1)=\log(QQ')$. Write $\ell_F=\E\log F$.
By exchangeability
$\ell_P=\ell_{P'}$ and $\ell_R=\ell_{R'}$. When the factor logarithms are
close to their means, the bounds $M^2/D$ and
$|H_2|<\max(A_1R_2,A_2R_1)$ lead to the respective thresholds
\[
 \Theta_1=2\ell_P-\ell_D,\qquad \Theta_2=\ell_A+\ell_R .
\]
Section~\ref{sec:conditions} specifies the margins above these thresholds needed
for recovery. Section~\ref{sec:regularization} gives the concentration of the
factor logarithms on a suitable subset of $\Omega$.

\subsection{Entropy savings from arithmetic recovery}\label{sec:intro-chain}

Under the collision distribution, define the data known at the two steps by
\[
 \given1=(\side,D),\qquad \given2=(\side,D,\wdp1).
\]
The tuple $\Rc$ determines $\side$ by \eqref{eq:intro-ratio}, and
$\Rc$ and $(D,\wdp1,\wdp2)$ determine each other. Thus
\begin{equation}\label{eq:intro-basic}
 \begin{aligned}
 \Ent(Z,Z')&=\Ent(Z,\bar Z')=\Ent(\side,\Rc,G)\\
 &=\Ent(\side)+\Ent(D\mid\side)
  +\Ent(\wdp1\mid\given1)+\Ent(\wdp2\mid\given2)+\Ent(G\mid\Rc).
 \end{aligned}
\end{equation}
The $o(n)$ bound is for $G/G'$ alone. The last term accounts separately for $G$.

\paragraph{The first list.}
For any partial list $\ls1$ of $\wdp1$ we have
\begin{equation}\label{eq:intro-split}
 \Ent(\wdp1\mid\given1)
 =\MI(\wdp1;\ls1\mid\given1)+\Ent(\wdp1\mid\given1,\ls1).
\end{equation}
Under exact recovery the last term vanishes. For fixed $\given1$, distinct
words then have disjoint sets of lists. If each word admits $b$ of the $m$
possible lists, there are at most $m/b$ words. In entropy terms we subtract
$\Ent(\ls1\mid\given1,\wdp1)$, the uncertainty in the choice of list.

For $P,P'\le M$, any list with $QQ'\ge M^2/D$ suffices. Given the collision,
record nonblank entries independently with probabilities depending only on
$D_i=\ind{p_i\mid D}$ and $\wdp{1,i}$. We leave a margin above the threshold
in expectation so that concentration makes failure unlikely. Then
\begin{equation}\label{eq:intro-mutual}
 \begin{aligned}
 \MI(\wdp1;\ls1\mid\given1)
 &=\Ent(\ls1\mid\given1)-\Ent(\ls1\mid\given1,\wdp1)\\
 &\le\sum_i\MI(\wdp{1,i};\ls{1,i}\mid D_i)\\
 &=\sum_i\Ent(\wdp{1,i}\mid D_i)
   -\sum_i\Ent(\wdp{1,i}\mid D_i,\ls{1,i}).
 \end{aligned}
\end{equation}
Indeed, subadditivity bounds the first entropy by $\sum_i\Ent(\ls{1,i}\mid D_i)$.
The second equals $\sum_i\Ent(\ls{1,i}\mid D_i,\wdp{1,i})$ by the recording
rule. A blank at $p_i$ can mean that the prime was absent or that its
label was omitted. This local uncertainty can persist even when the
whole list and $\given1$ determine $\wdp1$.

\paragraph{Both lists.}
At the second step we condition on all of $\wdp1$, including the omitted letters.
For List~2 we use fresh independent randomness with recording probabilities
depending only on $(D_i,\wdp{1,i},\wdp{2,i})$. Splitting both word
entropies in \eqref{eq:intro-basic} gives
\begin{equation}\label{eq:intro-six}
 \begin{aligned}
 \Ent(Z,Z')={}&\Ent(\side)+\Ent(D\mid\side)\\
 &+\MI(\wdp1;\ls1\mid\given1)+\Ent(\wdp1\mid\given1,\ls1)\\
 &+\MI(\wdp2;\ls2\mid\given2)+\Ent(\wdp2\mid\given2,\ls2)\\
 &+\Ent(G\mid\Rc).
 \end{aligned}
\end{equation}
Under exact recovery the last term on each of the two middle lines vanishes.

\begingroup
\setlength{\abovedisplayskip}{9pt plus 2pt minus 5pt}
\setlength{\belowdisplayskip}{\abovedisplayskip}
\setlength{\belowdisplayshortskip}{6pt plus 2pt minus 2pt}
\paragraph{The contribution of a prime.}
Put $G_i=\ind{p_i\mid G}$. The pairs $(Z_i,\bar Z'_i)$ and $(G_i,\Rc_i)$ determine each other. Hence
\[
 \Ent(Z_i,\bar Z'_i)=\Ent(D_i)+\Ent(\wdp{1,i}\mid D_i)
 +\Ent(\wdp{2,i}\mid D_i,\wdp{1,i})+\Ent(G_i\mid\Rc_i).
\]
Write $s_{1,i},s_{2,i}$ for the two \emph{savings}
\begin{equation}\label{eq:intro-savings}
 s_{1,i}=\Ent(\wdp{1,i}\mid D_i,\ls{1,i}),\qquad
 s_{2,i}=\Ent(\wdp{2,i}\mid D_i,\wdp{1,i},\ls{2,i}).
\end{equation}
If recovery fails with probability $o(1)$, Lemma~\ref{lem:tensor} bounds the
two conditional word entropies in \eqref{eq:intro-six} by $o(n)$. Applying
\eqref{eq:intro-mutual} to both lists and subadditivity to $D,G$ gives
\begin{equation}\label{eq:intro-saving}
 \Ent(Z,Z')\le\Ent(\side)+\sum_i C_i+o(n),\qquad
 C_i=\Ent(Z_i,\bar Z'_i)-s_{1,i}-s_{2,i}.
\end{equation}
Thus we save $s_{1,i}+s_{2,i}$ bits over the $i$th term of
\eqref{eq:intro-subadd}, up to a total error of $o(n)$ since $\Ent(\side)=o(n)$.
Independently erasing more entries can only increase the savings.
It also lowers the list weights. We seek recording probabilities that give
$\sum_i C_i\le(2-\delta)n$ and keep both lists above their weight thresholds
with high probability.

\paragraph{Local dependence.}
Put $I_i=\MI(Z_i;\bar Z'_i\mid G_i)$. By exchangeability $\bar Z_i,\bar Z'_i$
have the same distribution. When $G_i=1$ both equal $\sO$. Restricting
to $G_i=0$ therefore removes the same mass at $\sO$ from each distribution,
and on this event $\bar Z_i=Z_i$. Thus $\Ent(\bar Z'_i\mid G_i)=\Ent(Z_i\mid G_i)$.
Since $Z_i$ determines $G_i$,
\begin{equation}\label{eq:local-dependence}
 \Ent(Z_i,\bar Z'_i)=\Ent(Z_i)+\Ent(\bar Z'_i\mid G_i)-I_i
                    =2\Ent(Z_i)-\Ent(G_i)-I_i .
\end{equation}
For uniform $Z_i$ this gives
\begin{equation}\label{eq:two-savings}
 C_i=2+\tfrac34\log3
 -\underbrace{I_i}_{\text{local dependence}}
 -\underbrace{(s_{1,i}+s_{2,i})}_{\text{arithmetic recovery}} .
\end{equation}

\subsection{The benchmark distribution at a prime}\label{sec:intro-cost}

Consider the case where $Z_i$ is uniform and $I_i=0$. Then all the savings
in \eqref{eq:two-savings} must come from arithmetic recovery. We use this
case as a benchmark without assuming that it occurs at any prime.
Given $G_i=0$, the letters $Z_i,\bar Z'_i$ are then independent and uniform on
$\{\sX,\sY,\sO\}$. Given $G_i=1$, they equal $(\sG,\sO)$.
This determines the \emph{benchmark distribution}
\begin{equation}\label{eq:benchmark-law}
 \begin{array}{c|ccc}
  12\,\Pb(Z_i=r,\bar Z'_i=s)&\sX&\sY&\sO\\ \hline
  \sX&1&1&1\\
  \sY&1&1&1\\
  \sO&1&1&1\\
  \sG&0&0&3
 \end{array}
\end{equation}
The subscript $\mathrm b$ refers to this distribution at a single prime.
We assume no independence across primes. Interchanging the summands
lets us start with $A$ in place of $D$. For uniform $Z_i$, the benchmark
maximizes the average cost of these two orders under the rule of
Section~\ref{sec:rule} (Proposition~\ref{prop:scalar}). We first illustrate
the calculation starting with $D$ and using simpler recording probabilities.

By \eqref{eq:local-dependence}, $\Hb(Z_i,\bar Z'_i)=2+\tfrac34\log3\approx3.189$ bits.
Since $\ell_F=\sum_i(\log p_i)\Prob(p_i\mid F)$, the coefficients of
$\log p_i$ in $\Theta_1,\Theta_2$ have benchmark values
\[
 2\Pb(p_i\mid P)-\Pb(p_i\mid D)=2\cdot\tfrac16-\tfrac1{12}=\tfrac14,\qquad
 \Pb(p_i\mid A)+\Pb(p_i\mid R)=\tfrac1{12}+\tfrac16=\tfrac14 .
\]
We first take $\Pb(\ls{j,i}\ne\blank)=1/4$ to match these coefficients
in expectation. Writing $s_j$ for $s_{j,i}$ at the benchmark, we need
$s_1+s_2>\tfrac34\log3\approx1.189$ bits by \eqref{eq:two-savings}.
\paragraph{List 1.}
Each of $\sP,\sP'$ has mass $1/6$. Recording either with probability
$(1/4)/(1/3)=3/4$ gives
\begin{equation}\label{eq:intro-blank}
 \Pb(D_i=0,\ls{1,i}=\blank,\wdp{1,i}=w)
 =\begin{cases}
  (1/6)(1/4)=1/24 & w\in\{\sP,\sP'\},\\
  1-1/12-1/3=14/24 & w=\blank .
 \end{cases}
\end{equation}
Only blanks with $D_i=0$ contribute to $s_1$. Writing $\Ent$ for the entropy
of a probability vector and $h(t)=\Ent(t,1-t)$, we get
\[
 s_1=\tfrac{16}{24}\Ent\left(\tfrac1{16},\tfrac1{16},\tfrac{14}{16}\right)
 \approx0.446\ \text{bits}.
\]

\begin{figure}[!t]
\centering
\begin{tikzpicture}[x=\dimexpr\linewidth-1pt\relax,y=.93pt,
 font=\fontsize{9}{11}\selectfont,
 every node/.style={inner sep=0pt,outer sep=0pt},
 stage/.style={inner sep=3pt},entry/.style={anchor=west},
 num/.style={anchor=east},fork/.style={->,thin}]
 \draw[line width=.5pt] (0,0)--(1,0);
 \node at (.27,-10) {Collision distribution};
 \node at (.690,-10) {One prime};
 \node[num] at (.991,-10) {Benchmark (bits)};
 \draw[thin](.008,-19)--(.534,-19);
 \draw[thin](.558,-19)--(.825,-19); \draw[thin](.84,-19)--(.994,-19);
 \node at (.047,-29) {Data};
 \node[entry] at (.130,-29) {Term given $\side$};
 \node[entry] at (.329,-29) {Bound};
 \node[entry] at (.560,-29) {Local term};
 \node[num] at (.902,-29) {Cost};
 \node[num] at (.992,-29) {Saving};
 \draw[thin](0,-39)--(1,-39);
 \node[stage] (d) at (.047,-51) {$D$};
 \node[stage] (p) at (.047,-81) {$\wdp1$};
 \node[stage] (r) at (.047,-125) {$\wdp2$};
 \node[stage] (g) at (.047,-155) {$G$};
 \foreach \n/\m in {d/p,p/r,r/g} \draw[fork] (\n.south)--(\m.north);
 \foreach \yb in {-51,-155} \draw[fork] (.083,\yb)--(.117,\yb);
 \foreach \yb in {-81,-125} {
  \draw[thin] (.083,\yb)--(.092,\yb);
  \foreach \delta in {-10,10} \draw[fork] (.092,\yb)--(.117,\yb+\delta);
 }
 \node[entry] at (.130,-51) {$\Ent(D\mid\side)$};
 \node[entry] at (.130,-71) {$\MI(\wdp1;\ls1\mid\given1)$};
 \node[entry] at (.130,-91) {$\Ent(\wdp1\mid\given1,\ls1)$};
 \node[entry] at (.130,-115) {$\MI(\wdp2;\ls2\mid\given2)$};
 \node[entry] at (.130,-135) {$\Ent(\wdp2\mid\given2,\ls2)$};
 \node[entry] at (.130,-155) {$\Ent(G\mid\Rc)$};
 \foreach \yb in {-51,-71,-115,-155} \node[entry] at (.329,\yb) {Sum over primes};
 \node[entry] at (.329,-91) {$0$ (first determinant)};
 \node[entry] at (.329,-135) {$0$ (second determinant)};
 \node[entry] at (.560,-51) {$\Ent(D_i)$};
 \node[entry] at (.560,-71) {$\MI(\wdp{1,i};\ls{1,i}\mid D_i)$};
 \node[entry] at (.560,-91) {$\Ent(\wdp{1,i}\mid D_i,\ls{1,i})$};
 \node[entry] at (.560,-115) {$\MI(\wdp{2,i};\ls{2,i}\mid D_i,\wdp{1,i})$};
 \node[entry] at (.560,-135) {$\Ent(\wdp{2,i}\mid D_i,\wdp{1,i},\ls{2,i})$};
 \node[entry] at (.560,-155) {$\Ent(G_i\mid\Rc_i)$};
 \foreach \yb/\v in {-51/0.414,-71/0.754,-115/0.554,-155/0.270}
    \node[num] at (.902,\yb) {$\v$};
 \node[num] at (.992,-91) {$0.446$};
 \node[num] at (.992,-135) {$0.750$};
 \draw[thin](0,-167)--(1,-167);
 \node[entry] at (.012,-179) {Benchmark total \enspace $\Hb(Z_i,\bar Z'_i)\approx3.189$ bits};
 \node[num] at (.902,-179) {$1.993$};
 \node[num] at (.992,-179) {$1.196$};
 \draw[line width=.5pt] (0,-190)--(1,-190);
\end{tikzpicture}
\caption{Costs and savings in \eqref{eq:intro-six} under exact recovery.
In the two rows marked $0$, the determinant bounds make the conditional
entropy of the whole word zero. The remaining uncertainty at a single
prime is the saving over \eqref{eq:intro-subadd}. Totals use unrounded values.}
\label{fig:chain}
\end{figure}
\Needspace{4\baselineskip}
\paragraph{List 2.}
The five cells $B,C,A,V,V'$ have total mass $5/12$.
Recording each nonblank letter with probability $(1/4)/(5/12)=3/5$
gives $s_2\approx0.698$ and a cost of $2.045$ bits.

To improve this cost, omit labels with probability $\pi_B$ on $B,C$ and
$\pi_A$ on $A,V,V'$. Keeping the same expected weight requires $2\pi_B+3\pi_A=2$,
since we must omit mass $5/12-1/4=2/12$.

For $\wdp{1,i}=\sP$, blanks on List~2 come from $U$ and from omissions
in $B$, with joint masses $1/12$ and $\pi_B/12$. Thus the conditional
probability of $\sR'$ given $\sP$ and a blank is $\pi_B/(1+\pi_B)$. The case
$\sP'$ is symmetric. For $D_i=0$ and $\wdp{1,i}=\blank$, a blank leaves
four possibilities. The forced blanks come from $(Z_i,\bar Z'_i)=(\sG,\sO)$
and $(\sO,\sO)$, of total mass $1/4+1/12=4/12$. Each of $A,V,V'$
contributes $\pi_A/12$, so each omitted label has conditional probability
$\pi_A/(4+3\pi_A)$.

If an omitted label accounts for a fraction $t>0$ of the blank mass in
a given case, the partial derivative of the saving with respect to that
label's omitted mass is $\log(1/t)$ (Section~\ref{sec:blank}). This suggests
equating $\pi_B/(1+\pi_B)$ and $\pi_A/(4+3\pi_A)$, giving
$\pi_B=(9-\sqrt{73})/4\approx0.114$. We take the nearby fractions
$\pi_B=1/8$ and $\pi_A=7/12$. These give recording probabilities
$7/8$ and $5/12$ and conditional probabilities $1/9$ and $7/69$.
The blank masses are \mbox{$2(1+\pi_B)/12=3/16$} and \mbox{$(4+3\pi_A)/12=23/48$}.
Thus
\[
 \begin{aligned}
 s_2&=\tfrac3{16}h(1/9)+\tfrac{23}{48}
 \Ent\left(\tfrac{48}{69},\tfrac7{69},\tfrac7{69},\tfrac7{69}\right)
 \approx0.750\ \text{bits},\\
 \Hb(Z_i,\bar Z'_i)-s_1-s_2&\approx3.189-0.446-0.750=1.993<2.
 \end{aligned}
\]
Figure~\ref{fig:chain} summarizes the calculation. By continuity we can
record slightly more on both lists, exceeding the thresholds in expectation
while keeping the cost below two bits.

\endgroup
\paragraph{Other local distributions.}
The rule giving $1.993$ bits at the benchmark can give $C_i>2$
even for uniform $Z_i$.
For $N=30$, sample collisions on the eight ordered pairs given by
$5=2+3$, $7=1+6=2+5$, $9=3+6$ and their reversals. At $p_i=3$, in the order of
\eqref{eq:benchmark-law}, we obtain
\begin{equation}\label{eq:example-thirty}
 \frac1{32}\begin{pmatrix}3&3&2\\3&3&2\\2&2&4\\0&0&8\end{pmatrix},
 \qquad I_i\approx0.033,\quad s_{1,i}+s_{2,i}\approx1.129,\quad C_i\approx2.026.
\end{equation}
The loss in savings exceeds $I_i$. We therefore adapt the recording
probabilities to the local distribution. Since restriction can change
this distribution, we first choose a subset $\Omega^*$ on which the
factor logarithms and list weights concentrate for every choice of local
recording probabilities (Section~\ref{sec:regularization}). We retain
$\Ent(Z)=2n-o(n)$ and $\Prob(Z=Z')=o(1)$ by Section~\ref{sec:sampling}.

Section~\ref{sec:rule} gives a local distribution for which imposing the
thresholds prime by prime would force us to record every nonblank letter
and pay two bits. Since the thresholds apply to total weights, we can
omit more on List~2 at such primes and record more at others.

For uniform $Z_i$, Proposition~\ref{prop:scalar} bounds the average cost
of the two orders by $1.999$ bits. When the marginals are nearly uniform on average,
Proposition~\ref{prop:local-policy} compares the two totals and gives a
single order with $\sum_i C_i\le(2-\delta)n$ and
$\E\mass(\ls j)\ge\Theta_j+\delta\log N$ for some fixed $\delta>0$.
Concentration now gives recovery with probability $1-o(1)$, so
\eqref{eq:intro-saving} contradicts the lower bound on $\Ent(Z)$.

For $N>1$ and admissible coefficients, Section~\ref{sec:fibers} proves
$\Prob\{r(S)\ge L\}\ll 2^{-c/\eta}$ for absolute $L,c>0$,
where $\eta=\sum_i(\log p_i/\log N)^2$. For comparable $\log p_i$,
$\eta\asymp1/n$. In Section~\ref{sec:non_flat_case} we fix the parts of both
divisors supported on the $k$ largest primes and deduce
$\Prob\{r(S)\ge L\,8^k\}\ll 2^{-c_1k}$ for $1\le k\le n/2$ and some
absolute $c_1>0$. Summing this bound gives \eqref{eq:moment}.

\paragraph{Acknowledgments.}
I am grateful to my advisor, Larry Guth, for many helpful
discussions and for his detailed comments on earlier drafts
of this paper, which greatly improved the exposition.

\Needspace{19\baselineskip}
\section{Sampling within sum fibers and the two gcds}\label{sec:fibers-start}

\subsection{Words, weights and entropy}\label{sec:representation-fibers}

Fix a squarefree integer $N=p_1\cdots p_n>1$ and admissible coefficients
$\lambda,\mu$. Write $v_p(F)$ for the exponent of $p$ in $F$. Thus in
\eqref{eq:letters} we have $Z_i=(v_{p_i}(X),v_{p_i}(Y))$ and $G_i=\ind{Z_i=\sG}$.
A uniform word in $\Sigma^n$ represents two independent uniform divisors. Put
\begin{equation}\label{eq:weights}
 w_i=\log p_i,\quad W=\log N,\quad \nu_i=w_i/W,\quad
 \eta=\eta(N)=\sum_i\nu_i^2 .
\end{equation}
Then $\sum_i\nu_i=1$ and $\eta\ge1/n$. For a set $I$ of coordinates
write $\nu(I)=\sum_{i\in I}\nu_i$. Each prime has weight one in the
entropy bounds and weight $w_i$ in the logarithmic sizes of the factors.

For $f(t)=-t\log t$ with $f(0)=0$, write
$\Ent(q_1,\ldots,q_m)=\sum_j f(q_j)$ and $h(t)=\Ent(t,1-t)$.
For finite-valued random variables we use
\[
 \begin{aligned}
 \Ent(U,V\mid K)&=\Ent(U\mid K)+\Ent(V\mid U,K),\\
 \MI(U;V\mid K)
 &=\Ent(U\mid K)-\Ent(U\mid V,K)
 =\Ent(V\mid K)-\Ent(V\mid U,K).
 \end{aligned}
\]
We also use $\Ent(U)\le\log|\operatorname{supp}U|$,
subadditivity and the fact that conditioning reduces entropy
\cite{TaoEntropy}.

\Needspace{9\baselineskip}
\subsection{Sampling within fibers and the diagonal probability}\label{sec:sampling}

Write $G(z)=\gcd(X(z),Y(z))$. Let $(Z,Z')$ have the collision
distribution on a nonempty set $\Omega^*\subseteq\Sigma^n$
as in Definition~\ref{def:collision}. For $z,z'\in\Omega^*_s$ we have
\[
 \Prob(Z=z,Z'=z')=\frac1{|\Omega^*|\,|\Omega^*_s|}.
\]
Thus the common sum $S=S(Z)=S(Z')$ has law
$\Prob(S=s)=|\Omega^*_s|/|\Omega^*|$. Conditional on $S=s$, the two
words are independent and uniform on $\Omega^*_s$. Hence $Z,Z'$ are
exchangeable and each is uniform on $\Omega^*$. Moreover,
\begin{equation}\label{eq:diagonal-formula}
 \Prob(Z=Z')=\sum_{s:\Omega^*_s\ne\emptyset}
 \frac{|\Omega^*_s|}{|\Omega^*|}\frac1{|\Omega^*_s|}
 =\frac{|S(\Omega^*)|}{|\Omega^*|}.
\end{equation}
Suppose $\Omega^*\subseteq\Omega$ with $|\Omega^*|\ge\beta|\Omega|$
for some $\beta>0$. Suppose also that each nonempty fiber of $\Omega$
has size at least $L$. Put $\alpha=|\Omega|/4^n$ as in \eqref{eq:intro-target}.
Since $|S(\Omega^*)|\le|S(\Omega)|\le|\Omega|/L$, we obtain
\begin{equation}\label{eq:dense-source}
 2n+\log\alpha+\log\beta\le\Ent(Z)\le\Ent(Z,Z'),\qquad
 \Prob(Z=Z')\le\frac1{\beta L}.
\end{equation}
Thus $\Ent(Z,Z')\le(2-\delta)n$ implies $\alpha\le\beta^{-1}2^{-\delta n}$.
Since \eqref{eq:dense-source} requires no lower bound on individual
fiber sizes in $\Omega^*$, we may choose $\Omega^*$ to control
fluctuations in the sizes of the factors.

\subsection{The reduced ratio of the two gcds}\label{sec:ratio}

Write $(X,Y)=G(x,y)$ and $(X',Y')=G'(x',y')$, where
$G=\gcd(X,Y)$ and $G'=\gcd(X',Y')$. Thus $\gcd(x,y)=\gcd(x',y')=1$.
To express $G/G'$ in lowest terms, put
\begin{equation}\label{eq:ratio}
 g=\gcd(G,G'),\qquad \Gamma=G/g,\qquad \Gamma'=G'/g,\qquad
 \side=(\Gamma,\Gamma').
\end{equation}
The equation for the reduced pairs is
\begin{equation}\label{eq:reduced-sum}
 \Gamma(\lambda x+\mu y)=\Gamma'(\lambda x'+\mu y').
\end{equation}
Each prime dividing $\Gamma\Gamma'$ divides $S$ and exactly one of $G,G'$.
Section~\ref{sec:extra} bounds the entropy of $\side$ and the expected
logarithmic sizes of its entries.

\begin{lemma}\label{lem:sum-states}
If $p_i\mid S$, then $Z_i,Z'_i\in\{\sG,\sO\}$. In particular
$\gcd(\Gamma\Gamma',xyx'y')=1$.
\end{lemma}
\begin{proof}
Suppose $p_i\mid S$. Since $\lambda,\mu$ are units modulo $p_i$,
we have $p_i\mid X$ if and only if $p_i\mid Y$. The same holds for
$X',Y'$. By squarefreeness, division by the respective gcds removes
every occurrence of $p_i$. The last assertion follows since every
prime dividing $\Gamma\Gamma'$ divides $S$.
\end{proof}

Let $\Rc=(x,y,x',y')$. At $p_i$ its cell in \eqref{eq:intro-grid} is
\begin{equation}\label{eq:reduced-letters}
 \Rc_i=(\bar Z_i,\bar Z'_i),\qquad
 \bar Z_i=(v_{p_i}(x),v_{p_i}(y)),\quad
 \bar Z'_i=(v_{p_i}(x'),v_{p_i}(y')).
\end{equation}
The pair $(G_i,\Rc_i)$ is equivalent to $(Z_i,\bar Z'_i)$.
At the level of whole words the sum identity also recovers $G'$,
since
\[
 \frac{G}{G'}=\frac{\lambda x'+\mu y'}{\lambda x+\mu y}.
\]
Thus $\side$ is a function of $\Rc$ and $(\Rc,G)$ determines $(Z,Z')$.
In particular,
\begin{equation}\label{eq:basic-chain}
 \Ent(Z,Z')=\Ent(Z,\bar Z')=\Ent(\Rc,G)=\Ent(\side)+\Ent(\Rc\mid\side)+\Ent(G\mid\Rc).
\end{equation}
\subsection{The cost of specifying the gcd ratio}\label{sec:extra}

For each word $z$ put
\[
 T(z)=\frac{\gcd(S(z),N)}{G(z)},\qquad
 \mathcal X(z)=\{i:p_i\mid T(z)\},\qquad
 \mathsf m(z)=\frac{|\mathcal X(z)|}{n}+\frac{\log T(z)}{W}.
\]
The two terms in $\mathsf m$ measure the number and the logarithmic
weight of the extra primes. The first controls the entropy cost in
\eqref{eq:basic-chain}. The second controls the size of the coefficients
in \eqref{eq:reduced-sum}.

\begin{proposition}\label{prop:gcd-cost}
Consider a sequence of collision distributions on sets $\Omega^*$ as
in Section~\ref{sec:sampling}. Write $T=T(Z)$ and suppose
\[
 D_0=\log(4^n/|\Omega^*|)=2n-\Ent(Z),\qquad \eta(1+D_0)=o(1).
\]
Then
\begin{equation}\label{eq:ratio-price}
 \Ent(\side)\le2\Ent(T)=o(n),\qquad
 \E\log\max\{\Gamma,\Gamma'\}=o(W).
\end{equation}
\end{proposition}

We first deduce the proposition from a tail estimate for a uniform
word on the \emph{full} set $\Sigma^n$.
\begin{lemma}\label{lem:false-primes}
Let $X,Y$ be independent uniform divisors of a squarefree integer $N>1$.
Suppose that $\lambda,\mu$ are positive integers prime to $N$. Then for $0<\sigma\le1$,
\begin{equation}\label{eq:extra-tail}
 \Prob\{\mathsf m(Z)\ge \sigma\}\le
 4\cdot 2^{-\sigma^3/(512\eta)}.
\end{equation}
\end{lemma}

\begin{proof}[Proof of Proposition~\ref{prop:gcd-cost}]
For $Z$ uniform on $\Omega^*$, Lemma~\ref{lem:false-primes} gives
\[
 \Prob\{\mathsf m(Z)\ge\sigma\}
 \le 4\cdot 2^{D_0-\sigma^3/(512\eta)}=o(1)
\]
for each fixed $0<\sigma\le1$. Since $\mathsf m\le2$, we have
$\E\mathsf m(Z)=o(1)$. Put $T'=T(Z')$.
By squarefreeness, $T$ and $\mathcal X(Z)$ determine each other.
Subadditivity and concavity of $h$ give
\[
 \Ent(T)\le\sum_i h\bigl(\Prob\{i\in\mathcal X(Z)\}\bigr)
 \le n h\bigl(\E|\mathcal X(Z)|/n\bigr)=o(n).
\]
Since $G/G'=T'/T$, the pair $(T,T')$ determines $\side$. By exchangeability,
$\Ent(\side)\le\Ent(T,T')\le2\Ent(T)$ and
$\E\log\max\{\Gamma,\Gamma'\}\le2\E\log T=o(W)$.
\end{proof}

\begin{proof}[Proof of Lemma~\ref{lem:false-primes}]
Put $u_i=(1/n+\nu_i)/2$, $u(I)=\sum_{i\in I}u_i$ and
$\sigma_0=\sigma/2$. Then $\sum_i u_i=1$,
$\sum_i u_i^2\le(1/n+\eta)/2\le\eta$ and
$\mathsf m(Z)=2u(\mathcal X(Z))$. Let
$t=\lfloor\sigma_0^3/(128\eta)\rfloor$. The case $t=0$ is trivial.
Otherwise $n\ge1/\eta\ge128/\sigma_0^3$.

Let $J_0$ index the $k=\lfloor\sigma_0 n/4\rfloor$ smallest primes.
Then $u(J_0)\le k/n\le\sigma_0/4$ and $k\ge\sigma_0 n/8\ge t$.
We use $2t$ larger primes to impose a congruence on subset products
from $J_0$. The separation of the two prime ranges forces distinct
subsets with the same residue to have Hamming distance greater than $2t$.

Independently of $Z$, draw $2t$ indices with replacement according to
the probabilities $u_i$. Let $E$ be the event that the indices are
distinct and all lie in $\mathcal X(Z)\setminus J_0$.
By Cauchy--Schwarz the previously drawn indices have total mass at most
$\sqrt{2t\eta}\le\sigma_0/8$. Hence for any $Z$ with
$u(\mathcal X(Z))\ge\sigma_0$, each successive draw has probability at
least $\sigma_0/2$ of meeting both requirements. Thus
\begin{equation}\label{eq:test-lower}
 \Prob(E)\ge(\sigma_0/2)^{2t}\Prob\{\mathsf m(Z)\ge\sigma\}.
\end{equation}

Now fix a set $I$ of $2t$ indices outside $J_0$ and put
$Q=\prod_{i\in I}p_i$. Condition on $Y$ and the part $X_0$ of $X$
outside $J_0$. The event $I\subseteq\mathcal X(Z)$ requires
$\gcd(X_0Y,Q)=1$. In this case the remaining uniform subset product
$X_{J_0}=X/X_0$ must satisfy
\[
 X_{J_0}\equiv-\mu Y(\lambda X_0)^{-1}\pmod Q.
\]
Two distinct subsets of $J_0$ in this residue class have Hamming
distance greater than $2t$. Otherwise, after cancellation of common
factors modulo $Q$, each product contains at most $2t$ primes smaller
than every prime of $Q$. The two products are thus distinct positive
integers less than $Q$, contrary to the congruence.

The Hamming balls of radius $t$ about these subsets are disjoint.
Since each ball has at least $\binom kt$ elements,
$\Prob\{I\subseteq\mathcal X(Z)\}\le\binom kt^{-1}\le(t/k)^t$.
Averaging over the draws and using \eqref{eq:test-lower} yields
\[
 (\sigma_0/2)^{2t}\Prob\{\mathsf m(Z)\ge\sigma\}\le
 \Prob(E)\le\binom kt^{-1}.
\]
Consequently
\[
 \Prob\{\mathsf m(Z)\ge\sigma\}\le
 \left(\frac{4t}{\sigma_0^2 k}\right)^t\le4^{-t},
\]
since $1/\eta\le n$. This implies \eqref{eq:extra-tail}.
\end{proof}
\section{Entropy bounds for partial lists}\label{sec:pure-mark-reconstruction}

\subsection{Agreement of factor words and random recording}\label{sec:overlap}

Fix an alphabet $\mathcal A$ as in Definition~\ref{def:partial-list}
and put $m=|\mathcal A|$. A word $v$ is \emph{consistent} with
$\mathcal L$ if $\mathcal L$ is a partial list of $v$. Equivalently,
$v_i=\mathcal L_i$ whenever $\mathcal L_i\ne\blank$.
Define the weight of a list and the overlap of two factor words by
\[
 \mass(\mathcal L)=\sum_{i:\mathcal L_i\ne\blank} w_i,\qquad
 \operatorname{ov}(v,v')=\sum_{i:v_i=v'_i\ne\blank} w_i .
\]
For List~1 in Section~\ref{sec:intro-lists}, $\mass(\ls1)=\log(QQ')$.
Thus the recovery condition $QQ'\ge M^2/D$ becomes
$\mass(\ls1)\ge 2\log M-\log D$.

For the factor words $v,v'$ of $(F_a)_{a\in\mathcal A}$ and
$(F'_a)_{a\in\mathcal A}$, respectively,
\[
 \operatorname{ov}(v,v')=\sum_{a\in\mathcal A}\log\gcd(F_a,F'_a).
\]
Any two words consistent with $\mathcal L$ have overlap at least
$\mass(\mathcal L)$. Hence if $\mass(\mathcal L)$ exceeds the overlap of
every pair of distinct candidates, then at most one can be consistent with $\mathcal L$.

\paragraph{The recording rule.}
Let $\fword$ be a random factor word and $K$ the known data. At each $p_i$ let $K_i$ be a function of $K$.
For example, if $K=D$, we may take $K_i=\ind{p_i\mid D}$.
Given $(\fword,K)$, generate the entries of $\mathcal L$
independently. If $\fword_i=a\in\mathcal A$, set
\[
 \mathcal L_i=\begin{cases}
 a & \text{with probability }\alpha_{ia}(K_i),\\
 \blank & \text{with probability }1-\alpha_{ia}(K_i).
 \end{cases}
\]
If $\fword_i=\blank$, then $\mathcal L_i=\blank$.

We say that $U$ determines $V$ on an event $E$ if some
function $g$ satisfies $\Prob(E\cap\{V\ne g(U)\})=0$.
The data $U$ need not determine whether $E$ occurs.

\Needspace{15\baselineskip}
\begin{lemma}\label{lem:tensor}
Under this recording rule,
\begin{equation}\label{eq:pure-mark-global-information}
 \MI(\fword;\mathcal L\mid K)\le\sum_i\MI(\fword_i;\mathcal L_i\mid K_i).
\end{equation}
Let $E$ be a success event and $q=\Prob(E^c)$. If $(K,\mathcal L)$
determines $\fword$ on $E$, then
\begin{equation}\label{eq:mark-chain}
 \Ent(\fword\mid K)\le\sum_i\MI(\fword_i;\mathcal L_i\mid K_i)
                  +h(q)+qn\log(m+1).
\end{equation}
\end{lemma}
\begin{proof}
Since each $K_i$ is a function of $K$, subadditivity gives
$\Ent(\mathcal L\mid K)\le\sum_i\Ent(\mathcal L_i\mid K_i)$.
By conditional independence and the recording rule,
\[
 \Ent(\mathcal L\mid \fword,K)=\sum_i\Ent(\mathcal L_i\mid \fword_i,K_i).
\]
Subtracting yields \eqref{eq:pure-mark-global-information}.
For fixed $(K,\mathcal L)$ there is at most one possible word on $E$
and at most $(m+1)^n$ on $E^c$. Thus
\[
 \Ent(\fword\mid K,\mathcal L)
 \le\Ent(\one_E)+\Ent(\fword\mid K,\mathcal L,\one_E)
 \le h(q)+qn\log(m+1).
\]
Combining the two estimates proves \eqref{eq:mark-chain}.
\end{proof}

Expanding the mutual informations in \eqref{eq:pure-mark-global-information} yields
\[
 \Ent(\fword\mid K)\le\sum_i\Ent(\fword_i\mid K_i)
    -\sum_i\Ent(\fword_i\mid K_i,\mathcal L_i)
    +\Ent(\fword\mid K,\mathcal L).
\]
The second sum is the saving in Figure~\ref{fig:chain}. The determinant
bounds control the last term, which vanishes under exact recovery.

We evaluate the mutual informations in \eqref{eq:mark-chain} before
conditioning on success since such conditioning may destroy the
independence of the recording decisions.

\subsection{Conditional entropy of a blank entry}\label{sec:blank}

Fix $i$ and a value $\sigma$ of $K_i$. For $a\in\mathcal A$ write
\[
 \chi=\Prob(K_i=\sigma,\fword_i=\blank),\qquad
 k_a=\Prob(K_i=\sigma,\fword_i=a),\qquad
 z_a=k_a(1-\alpha_{ia}(\sigma)).
\]
Thus $z_a=\Prob(K_i=\sigma,\fword_i=a,\mathcal L_i=\blank)$.
Since a nonblank entry reveals the letter, only blanks contribute to
$\Ent(\fword_i\mid K_i,\mathcal L_i)$. Put
$s=\Prob(K_i=\sigma,\mathcal L_i=\blank)=\chi+\sum_{a\in\mathcal A}z_a$.
The contribution from $K_i=\sigma$ is
\begin{equation}\label{eq:residual}
 \Res\bigl(\chi;(z_a)_{a\in\mathcal A}\bigr)
 =f(\chi)+\sum_{a\in\mathcal A}f(z_a)-f(s)
 =s\Ent\left(\frac{\chi}{s},\left(\frac{z_a}{s}\right)_{a\in\mathcal A}\right),
\end{equation}
with value zero for $s=0$. This function is homogeneous of degree one.
We may list the $z_a$ in any order and omit zero entries.
For $z_a>0$ the derivative in $z_a$ is $\log(s/z_a)$, as used in
Section~\ref{sec:intro-cost}.
For $K_i=D_i$ and $\sigma=0$, the masses in
\eqref{eq:intro-blank} give $\Res(14/24;1/24,1/24)\approx0.446$.

Summing over $\sigma$ gives
\begin{equation}\label{eq:pure-mark-information-function}
 \MI(\fword_i;\mathcal L_i\mid K_i)
 =\Ent(\fword_i\mid K_i)-\sum_\sigma\Res\bigl(\chi;(z_a)_{a\in\mathcal A}\bigr),
\end{equation}
where the masses inside the sum depend on $\sigma$.

\Needspace{19\baselineskip}
\section{Recovery of the reduced representations}\label{sec:arith}

\subsection{Factorization and recovery order}

Let $(Z,Z')$ have the collision distribution on a nonempty set
$\Omega^*\subseteq\Sigma^n$. Applying \eqref{eq:intro-grid}
to the \emph{reduced} pairs, we obtain
\[
 A=\gcd(x,x'),\quad B=\gcd(x,y'),\quad
 C=\gcd(y,x'),\quad D=\gcd(y,y').
\]
The primes that divide exactly one of $x,y,x',y'$ contribute to
$U,V,U',V'$, respectively. All eight factors are pairwise coprime. Write
\begin{equation}\label{eq:pure-mark-eight-factors}
 \begin{aligned}
  x&=AP,  &x'&=AP',  &P&=BU,  &P'&=CU',\\
  y&=DR,  &y'&=DR',  &R&=CV,  &R'&=BV'.
 \end{aligned}
\end{equation}
The factors in each tuple $(P,P')$ and $(A,R,R')$ are pairwise
coprime as in Definition~\ref{def:partial-list}. A prime may occur
in both tuples, as $11$ does in Section~\ref{sec:intro-lists}.
Substitution in \eqref{eq:reduced-sum} gives
\begin{equation}\label{eq:collision-equation}
 \lambda A(\Gamma P-\Gamma'P')=\mu D(\Gamma'R'-\Gamma R).
\end{equation}

Given $\side=(\Gamma,\Gamma')$, we first specify $F_0=D$ in method
$\mD$ and $F_0=A$ in method $\mA$. We use the same method for all
collisions in $\Omega^*$. Figure~\ref{fig:paths} shows the two recovery
orders. The factors beside each word $\wdp j$ give its labels.
At step $j$ we want to recover $\wdp j$ from its partial list $\ls j$
and the data $\given j$ already known, where
\begin{equation}\label{eq:available}
 \given1=(\side,F_0),\qquad \given2=(\side,F_0,\wdp1).
\end{equation}
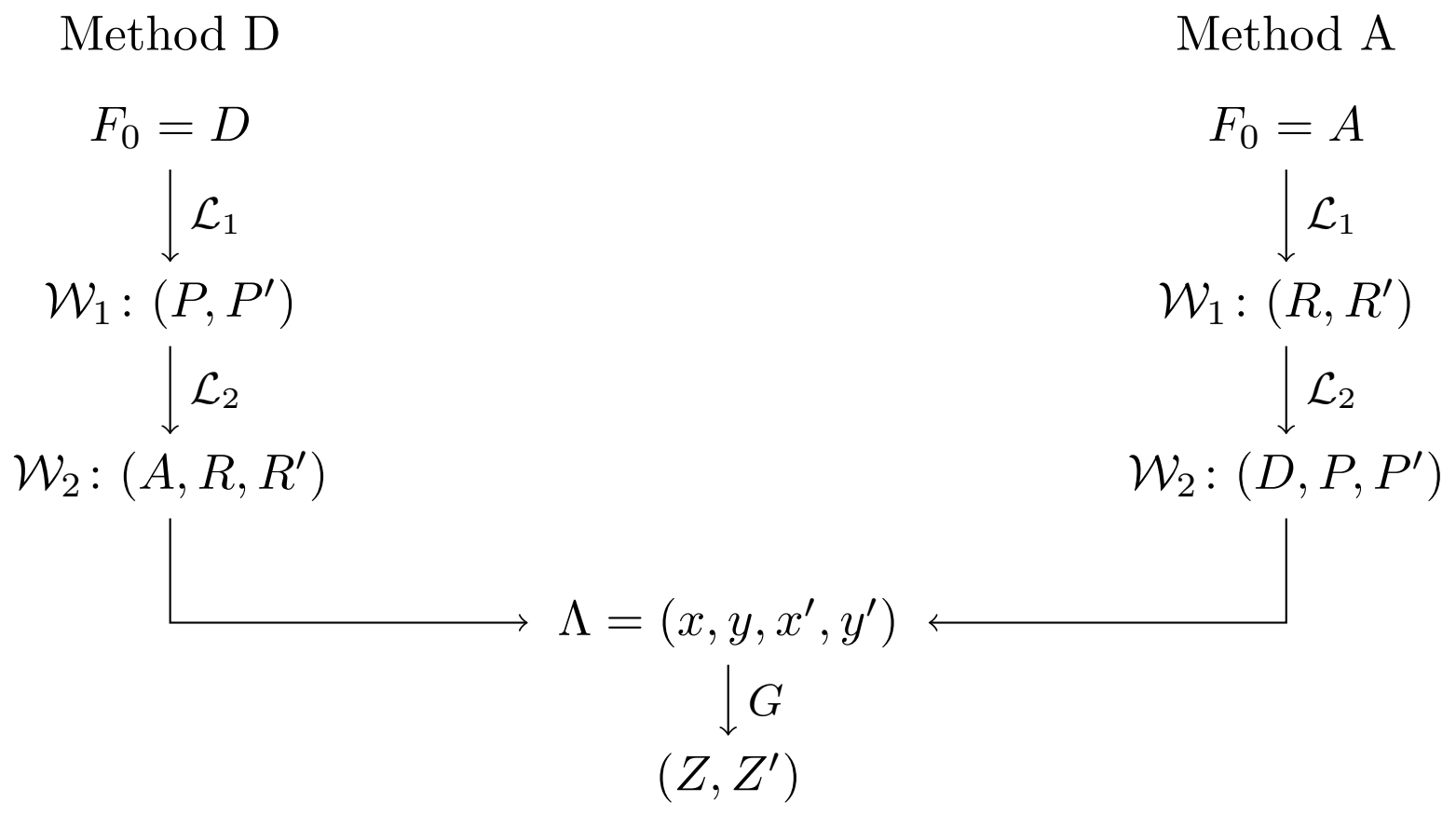
\begin{figure}[!ht]
\centering
\begin{tikzpicture}[x=\linewidth,y=.87pt,font=\small,
  every node/.style={inner sep=0pt,outer sep=0pt},
  stageword/.style={minimum height=17pt,inner xsep=6pt},
  suppliedword/.style={stageword},
  route/.style={->,thin},
  why/.style={font=\footnotesize,anchor=west,inner xsep=4pt}]
 \node at (.26,0) {Method $\mD$};
 \node at (.74,0) {Method $\mA$};
 \node[suppliedword] (d) at (.26,-22) {$F_0=D$};
 \node[suppliedword] (a) at (.74,-22) {$F_0=A$};
 \node[stageword] (p) at (.26,-63) {$\wdp1\colon (P,P')$};
 \node[stageword] (r) at (.74,-63) {$\wdp1\colon (R,R')$};
 \node[stageword] (ar) at (.26,-103) {$\wdp2\colon (A,R,R')$};
 \node[stageword] (dp) at (.74,-103) {$\wdp2\colon (D,P,P')$};
 \foreach \n/\m in {d/p,a/r} \draw[route] (\n.south)--node[why]{$\ls1$}(\m.north);
 \foreach \n/\m in {p/ar,r/dp} \draw[route] (\n.south)--node[why]{$\ls2$}(\m.north);
 \node[stageword] (quad) at (.5,-137) {$\Rc=(x,y,x',y')$};
 \draw[route] (ar.south) |- (quad.west);
 \draw[route] (dp.south) |- (quad.east);
 \node[stageword] (words) at (.5,-173) {$(Z,Z')$};
 \draw[route] (quad.south) --node[why]{$G$}(words.north);
\end{tikzpicture}
\caption{Recovery order given $\side$. Each step uses all previous
data in its column.}
\label{fig:paths}
\end{figure}

We prove the determinant bounds for method $\mD$.

\Needspace{18\baselineskip}
\subsection{The two determinant bounds}\label{sec:det}

\begin{lemma}[First list]\label{lem:first-overlap}
For two collisions with the same $(\side,D)$ and distinct pairs
$(P_1,P'_1),(P_2,P'_2)$,
\begin{equation}\label{eq:pure-mark-first-determinant}
 D\gcd(P_1,P_2)\gcd(P'_1,P'_2)
 \mid H_1:=P_1P'_2-P_2P'_1\ne0 .
\end{equation}
The three factors on the left are pairwise coprime.
\end{lemma}
\begin{proof}
Since $\lambda,\mu$ are admissible and $\gcd(A_j,D)=1$, we have
$\gcd(\lambda A_j,\mu D)=1$. Hence \eqref{eq:collision-equation} implies
$\mu D\mid\Gamma P_j-\Gamma'P'_j$ for $j=1,2$. Eliminating $\Gamma'$
from the two congruences modulo $D$ yields $D\mid\Gamma H_1$.
By Lemma~\ref{lem:sum-states}, $\gcd(\Gamma,D)=1$ and hence $D\mid H_1$.
Both gcds in \eqref{eq:pure-mark-first-determinant} divide $H_1$.
Pairwise coprimality of the three divisors follows from that of $D,P_1,P'_1$.
Finally, $H_1\ne0$ since the fractions $P_j/P'_j$ are in lowest terms
and the pairs are distinct.
\end{proof}

Once $P,P'$ are known, the integer $k=(\Gamma P-\Gamma'P')/(\mu D)$
is fixed. By \eqref{eq:collision-equation},
\begin{equation}\label{eq:pure-mark-completion}
 \Gamma'R'-\Gamma R=\lambda k A .
\end{equation}

\begin{lemma}[Second list]\label{lem:second-overlap}
For two collisions with the same $(\side,D,P,P')$ and distinct
triples $(A_1,R_1,R'_1),(A_2,R_2,R'_2)$,
\begin{equation}\label{eq:second-det}
 \gcd(A_1,A_2)\gcd(R_1,R_2)\gcd(R'_1,R'_2)
 \mid H_2:=A_1R_2-A_2R_1\ne0 .
\end{equation}
The three factors on the left are pairwise coprime.
\end{lemma}
\begin{proof}
Eliminating $k$ in \eqref{eq:pure-mark-completion} gives
\[
 \Gamma H_2=\Gamma'(A_1R'_2-A_2R'_1).
\]
The first two gcds divide $H_2$ directly. The third divides $\Gamma H_2$.
Since it is coprime to $\Gamma$ by Lemma~\ref{lem:sum-states}, it too
divides $H_2$. The three divisors are pairwise coprime since
$A_1,R_1,R'_1$ are. If $H_2=0$, the reduced fractions $A_j/R_j$ agree.
Hence $A_1=A_2$ and $R_1=R_2$. Equation~\eqref{eq:pure-mark-completion}
then implies $R'_1=R'_2$, contrary to the hypothesis.
\end{proof}

\subsection{Sufficient weights for unique recovery}\label{sec:conditions}

Write $\ell_F=\E\log F$ for each factor $F$. Exchangeability gives
$\ell_P=\ell_{P'}$ and $\ell_R=\ell_{R'}$. For method $\mD$ put
\begin{equation}\label{eq:thresholds}
 \Theta_1=2\ell_P-\ell_D,\qquad \Theta_2=\ell_A+\ell_R .
\end{equation}
For method $\mA$ interchange $A$ with $D$ and $P$ with $R$.
Fix $\varepsilon>0$ and define $E$ by
\begin{align}
 \max_{F\in\{A,D,P,P',R,R'\}}
       |\log F-\ell_F|&\le\varepsilon W,\label{eq:cond-size}\\
 \mass(\ls1)&>\Theta_1+3\varepsilon W,\label{eq:pure-mark-first-success}\\
 \mass(\ls2)&>\Theta_2+2\varepsilon W.\label{eq:pure-mark-second-success}
\end{align}
We call the outcomes in $E$ successful.

\Needspace{12\baselineskip}
\begin{proposition}\label{prop:recovery}
On $E$, $(\given1,\ls1)$ determines $\wdp1$ and $(\given2,\ls2)$
determines $\wdp2$. Consequently $(\side,F_0,\ls1,\ls2)$ determines
$\Rc$ on $E$.
\end{proposition}
\begin{proof}
Consider method $\mD$. For two successful outcomes with the same
$(\side,D)$ and different first words, positivity gives
\[
 |H_1|<\max(P_1P'_2,P_2P'_1)\le 2^{2\ell_P+2\varepsilon W}.
\]
Since $\log D\ge\ell_D-\varepsilon W$, Lemma~\ref{lem:first-overlap}
bounds the overlap by $2\ell_P-\ell_D+3\varepsilon W$.
By \eqref{eq:pure-mark-first-success} List~1 has greater weight.
Hence the first word is unique by Section~\ref{sec:overlap}.

For fixed $(\side,D,P,P')$ distinct second words give
$|H_2|<\max(A_1R_2,A_2R_1)\le2^{\ell_A+\ell_R+2\varepsilon W}$.
Thus Lemma~\ref{lem:second-overlap} and \eqref{eq:pure-mark-second-success}
give uniqueness at the second step. We recover $\Rc=(AP,DR,AP',DR')$.
For method $\mA$ interchange $(x,x')$ with $(y,y')$ and $\lambda$ with $\mu$.
\end{proof}

\subsection{The entropy bound for a collision}\label{sec:global}

Write $F_{0,i}=\ind{p_i\mid F_0}$. At each step we use the recording
rule of Section~\ref{sec:overlap} with local data
\[
 \given{1}_i=F_{0,i},\qquad \given{2}_i=(F_{0,i},\wdp{1,i}).
\]
The decisions use fresh independent randomness at each prime and step.
For either order define
\begin{equation}\label{eq:local-cost}
 s_{j,i}=\Ent(\wdp{j,i}\mid\given{j}_i,\ls{j,i}),\qquad
 C_i=\Ent(Z_i,\bar Z'_i)-s_{1,i}-s_{2,i}.
\end{equation}

\begin{proposition}\label{prop:global}
Let $(Z,Z')$ have the collision distribution on $\Omega^*$.
Fix a recovery order, recording probabilities as above and $\varepsilon>0$.
Put $q_{\rm fail}=\Prob(E^c)$ for the event $E$ in
\eqref{eq:cond-size}--\eqref{eq:pure-mark-second-success}. Then
\begin{equation}\label{eq:pure-mark-entropy-bound}
 \Ent(Z)\le\Ent(Z,Z')\le\Ent(\side)+\sum_i C_i+2h(q_{\rm fail})
                      +nq_{\rm fail}\log12 .
\end{equation}
\end{proposition}
\begin{proof}
Since $(F_0,\wdp1,\wdp2)$ and $\Rc$ determine each other,
\eqref{eq:basic-chain} gives
\[
 \Ent(Z,Z')=\Ent(\side)+\Ent(F_0\mid\side)
 +\sum_{j=1}^2\Ent(\wdp j\mid\given j)+\Ent(G\mid\Rc).
\]
Apply Lemma~\ref{lem:tensor} to the two word entropies using
Proposition~\ref{prop:recovery}. The alphabets including the blank
have sizes three and four, giving the stated error. By subadditivity
the remaining cost after specifying $\side$ is at most the sum over
primes of
\[
 \Ent(F_{0,i})+\sum_{j=1}^2\MI(\wdp{j,i};\ls{j,i}\mid\given{j}_i)
 +\Ent(G_i\mid\Rc_i).
\]
This equals $C_i$ by the chain rule, since $(F_{0,i},\wdp{1,i},\wdp{2,i})$
determines $\Rc_i$ and conversely.
\end{proof}

\Needspace{10\baselineskip}
\section{Local distributions and information costs}\label{sec:certificate}

\subsection{The ten states at a prime}\label{sec:ten}

Fix $p_i$ and consider the distribution of $(Z_i,\bar Z'_i)$ under
the collision distribution on $\Omega^*$. We take this marginal before
conditioning on $\side$, as in \eqref{eq:intro-mutual}.
The row $Z_i=\sG$ has only one entry since $p_i\mid S$ forces
$\bar Z_i=\bar Z'_i=\sO$ by Lemma~\ref{lem:sum-states}.

Write $q=(q_{\sX},q_{\sY},q_{\sO},q_{\sG})$ for the law of $Z_i$.
The other three rows form the matrix
\[
 M_{rs}=\Prob(Z_i=r,\bar Z'_i=s)
       =\Prob(G_i=0,\bar Z_i=r,\bar Z'_i=s),\qquad r,s\in\{\sX,\sY,\sO\}.
\]
The reduced letters are exchangeable. Removing the mass $q_{\sG}$
affects only the bottom right cell. Thus $M$ is symmetric.
In the order of \eqref{eq:intro-grid} we have
\begin{equation}\label{eq:ten-states}
 M=\begin{array}{c|ccc}
     &\sX&\sY&\sO\\ \hline
   \sX&a&b&e_X\\
   \sY&b&d&e_Y\\
   \sO&e_X&e_Y&\rho-q_{\sG}
   \end{array}
\end{equation}
Here $a=\Prob\{p_i\mid A\}$, $d=\Prob\{p_i\mid D\}$ and
$b=\Prob\{p_i\mid B\}=\Prob\{p_i\mid C\}$. Since the row sums are
$q_{\sX},q_{\sY},q_{\sO}$, we obtain
\[
 e_X=q_{\sX}-a-b,\qquad e_Y=q_{\sY}-d-b,\qquad
 \rho=1-2(q_{\sX}+q_{\sY})+t,
\]
where $t=a+d+2b$ is the probability that both reduced pairs use $p_i$
and $\rho=\Prob(\Rc_i=(\sO,\sO))$ is the probability that neither does.
In the order $G,O,A,D,B,C,U,U',V,V'$ the ten masses are
\begin{equation}\label{eq:ten-vector}
 \mathbf p=(q_{\sG},\rho-q_{\sG},a,d,b,b,e_X,e_X,e_Y,e_Y).
\end{equation}
Here $O$ denotes the bottom right cell of $M$. Write
$\Hcol=\Ent(\mathbf p)=\Ent(Z_i,\bar Z'_i)$ and
$\mathbf u=(1/4,1/4,1/4,1/4)$.

\begin{lemma}\label{lem:modified-law}
Let $m_r=M_{rr}$ for $r\in\{\sX,\sY,\sO\}$. If $q=\mathbf u$, then
$m_r\ge1/12$ for each $r$, with equality for all three letters exactly
at the benchmark distribution \eqref{eq:benchmark-law}. For general $q$,
\begin{equation}\label{eq:law-constraints}
 m_r\ge \tfrac23 q_r-\tfrac19(1-q_{\sG}).
\end{equation}
\end{lemma}
\begin{proof}
If $q_{\sG}=1$, both sides of \eqref{eq:law-constraints} vanish.
Otherwise put $E=\{G_i=0\}$. Conditional on $S=s$ and $E$, the reduced
letters are independent with common law $\pi_s$. Indeed, if $p_i\nmid s$,
then $E$ holds throughout the fiber and Section~\ref{sec:sampling} applies.
If $p_i\mid s$, both letters equal $\sO$. Hence
\[
 q_r=(1-q_{\sG})\E[\pi_S(r)\mid E],\qquad
 M_{rt}=(1-q_{\sG})\E[\pi_S(r)\pi_S(t)\mid E].
\]
In particular,
\[
 m_r-\tfrac23 q_r+\tfrac19(1-q_{\sG})
 =(1-q_{\sG})\E\bigl[(\pi_S(r)-\tfrac13)^2\mid E\bigr]\ge0.
\]
When $q=\mathbf u$ the left side is $m_r-1/12$. All three differences
vanish precisely when $\pi_S$ is uniform almost surely on $E$.
In that case every entry of $M$ is $1/12$, as required.
\end{proof}

\begin{definition}[The uniform marginal case]\label{def:domain}
For $q=\mathbf u$ let $\mathcal P$ consist of all triples $(a,d,b)$
for which $M$ in \eqref{eq:ten-states} is entrywise nonnegative
with diagonal entries at least $1/12$. Since $\rho=a+d+2b$ in this case,
\begin{equation}\label{eq:domain}
 \mathcal P=\bigl\{(a,d,b):\,
 a,d\ge\tfrac1{12},\quad b\ge0,\quad a+b,d+b\le\tfrac14,\quad
 a+d+2b\ge\tfrac13\bigr\}.
\end{equation}
\end{definition}
We will work on all of $\mathcal P$, including triples that may not arise
from collisions. Write $\mathbf p_{\mathrm b}$ for the benchmark
\eqref{eq:benchmark-law}, which has $a=d=b=1/12$. For $q=\mathbf u$,
\eqref{eq:local-dependence} gives
\begin{equation}\label{eq:info-def}
 \mathcal I(\mathbf p):=\MI(Z_i;\bar Z'_i\mid G_i)
 =\Ent(\mathbf p_{\mathrm b})-\Ent(\mathbf p).
\end{equation}
This identity holds throughout $\mathcal P$ since the row and column
sums of $M$ are all $1/4$.

\paragraph{Remark.}
For ordinary sums on $\Sigma^n$, exchange of the summands gives
$\pi_s(\sX)=\pi_s(\sY)\le1/2$ in Lemma~\ref{lem:modified-law}.
Thus $a=d=b=\tfrac34\E[\pi_S(\sX)^2\mid G_i=0]\in[1/12,1/8]$.
The upper endpoint occurs if every sum determines the unordered pair.
Restriction to $\Omega^*$ can break the symmetry.

\Needspace{16\baselineskip}
\subsection{Omissions, list weights and entropy}\label{sec:list-costs}

For method $\mD$, \eqref{eq:available} and Section~\ref{sec:global} give
$\given{1}_i=D_i$ and $\given{2}_i=(D_i,\wdp{1,i})$. Write
\[
 u_X=q_{\sX}-a=b+e_X,\qquad u_Y=q_{\sY}-d=b+e_Y
\]
for the probabilities that $p_i$ divides $P$ and $R$, respectively.
The table gives the joint masses of $\given{j}_i$ and $\wdp{j,i}$.
A dash denotes an impossible letter. Both words are blank on primes of $D$.
\begin{center}
\begin{tabular}{@{}clcccc@{}}
\toprule
 & Known case & $\sP$ & $\sP'$ & & $\blank$\\
\midrule
List 1 & outside $D$ & $u_X$ & $u_X$ && $1-d-2u_X$\\
\midrule
 & & $\sA$ & $\sR$ & $\sR'$ & $\blank$\\
\midrule
List 2 & in $P$ & --- & --- & $b$ & $e_X$\\
       & in $P'$ & --- & $b$ & --- & $e_X$\\
       & outside $D,P,P'$ & $a$ & $e_Y$ & $e_Y$ & $\rho$\\
\bottomrule
\end{tabular}
\end{center}

Let $z_X$ be the mass omitted from each of $P,P'$ on List~1.
On List~2 omit mass $z_B$ from each of $B,C$ and masses
$z_A,z_Y,z_Y$ from $A,V,V'$, respectively. Omitting mass $z$
from a class of mass $k>0$ means recording with probability
$1-z/k$. A class of zero mass requires no choice.
The coordinatewise bounds are
\[
 0\le(z_X,z_B,z_A,z_Y)\le(u_X,b,a,e_Y).
\]

If we record every nonblank letter, the expected weights are $2\ell_P$
and $\ell_A+2\ell_R$. Their differences from the thresholds in
\eqref{eq:thresholds} are $\ell_D$ and $\ell_R$, respectively.
Subtracting the expected weights of the omissions yields
\begin{equation}\label{eq:mass-sums}
 \begin{aligned}
 \E\mass(\ls1)-\Theta_1&=\sum_i w_i(d_i-2z_{X,i}),\\
 \E\mass(\ls2)-\Theta_2&=\sum_i w_i(u_{Y,i}-2z_{B,i}-z_{A,i}-2z_{Y,i}).
 \end{aligned}
\end{equation}

\Needspace{10\baselineskip}
\paragraph{Information costs.}
For omissions $\mathbf z=(z_X,z_B,z_A,z_Y)$ write $C_D(\mathbf p;\mathbf z)$
for the cost in \eqref{eq:local-cost} in method $\mD$.
For example, if $p_i\mid P=BU$, a blank on List~2 arises either from
$U$ or from an omitted $\sR'$ at a prime of $B$. Hence for $e_X+z_B>0$,
\[
 \Prob\bigl(\wdp{2,i}=\sR'\,\big|\, \wdp{1,i}=\sP,\ls{2,i}=\blank\bigr)
 =\frac{z_B}{e_X+z_B}.
\]
With the benchmark distribution and the recording probabilities of
Section~\ref{sec:intro-cost}, this probability is $1/9$. The cases
$p_i\mid P$ and $p_i\mid P'$ each contribute $\Res(e_X;z_B)$ to the
saving. Applying \eqref{eq:pure-mark-information-function} to all rows yields
\begin{equation}\label{eq:pure-CD}
 \begin{split}
 C_D(\mathbf p;\mathbf z)=\Hcol
 &-\Res(1-d-2u_X;z_X,z_X)\\
 &-2\Res(e_X;z_B)-\Res(\rho;z_A,z_Y,z_Y).
 \end{split}
\end{equation}
The first term subtracted comes from List~1 and the other two from List~2.
Interchanging $(q_{\sX},a,e_X)$ and $(q_{\sY},d,e_Y)$ gives the cost
$C_A$ for method $\mA$.

\subsection{The choice of omissions on the second list}\label{sec:rule}

For method $\mD$, each summand in \eqref{eq:mass-sums} is nonnegative if
\[
 2z_X\le d,\qquad 2z_B+z_A+2z_Y\le u_Y .
\]
These restrictions can force both costs to equal two bits.
Indeed, for $q=\mathbf u$, $a=d=1/4$ and $b=0$ we have $u_X=u_Y=0$.
List~1 is then blank and no omissions are allowed on List~2.
Since the four states $G,O,A,D$ have equal mass, $C_D=C_A=\Hcol=2$.

The conditions \eqref{eq:pure-mark-first-success} and \eqref{eq:pure-mark-second-success}
involve only sums over primes. To redistribute the allowance for omissions
on List~2, we compare $A$ and $R$. Since $Y\ne Y'$ off the diagonal,
\eqref{eq:pure-mark-completion} gives
\[
 A\le|\Gamma'R'-\Gamma R|<\max(\Gamma'R',\Gamma R).
\]
On the diagonal we use $A\le N$. By exchangeability $\ell_{R'}=\ell_R$.
Taking logarithms and using $\max(x,y)=(x+y+|x-y|)/2$, we obtain
\begin{equation}\label{eq:compare-AR}
 \ell_A-\ell_R\le
 \E\log\max\{\Gamma,\Gamma'\}
 +\tfrac12\E|\log R-\log R'|+W\Prob(Z=Z').
\end{equation}
For $0\le\theta\le1$ consider the modified bounds
\begin{equation}\label{eq:omission}
 2z_X\le d,\qquad 2z_B+z_A+2z_Y\le \widetilde u_Y,\qquad
 \widetilde u_Y=(1-\theta)u_Y+\theta a.
\end{equation}
For $\theta>0$ we may now omit letters from $A$ in the example above.
The change in the total weight allowed for omissions on List~2 is
\[
 \sum_i w_i(\widetilde u_{Y,i}-u_{Y,i})=\theta(\ell_A-\ell_R).
\]
Thus \eqref{eq:compare-AR} bounds any increase. We take $\theta=1/64$ in
\eqref{eq:omission}, a convenient choice for the local entropy inequality
in Proposition~\ref{prop:scalar}.

\paragraph{The recording probabilities.}
Divide $d$ equally between $P,P'$ on List~1. On List~2 omit one
eighth of each of $B,C$ as in Section~\ref{sec:intro-cost} and divide the
remaining allowance equally among $A,V,V'$. On both lists we cap each
omission at the available mass. Thus
\begin{equation}\label{eq:fixed-omissions}
 \begin{aligned}
 z_X&=\min(u_X,d/2),& z_B&=b/8,\\
 z_A&=\min(a,v),& z_Y&=\min(e_Y,v),\qquad
 v=\frac{\widetilde u_Y-2z_B}{3}=\frac{a+63e_Y+47b}{192}.
 \end{aligned}
\end{equation}
For method $\mA$ interchange $x$ and $y$. To allow a positive margin
in both list weights, multiply all four omissions in
\eqref{eq:fixed-omissions} by $1-\zeta$. Write $C_{D,\zeta}(\mathbf p)$
and $C_{A,\zeta}(\mathbf p)$ for the resulting costs and put
\[
 \overline C_\zeta(\mathbf p)=\tfrac12\bigl(C_{D,\zeta}(\mathbf p)
                                  +C_{A,\zeta}(\mathbf p)\bigr).
\]
At $\zeta=0$ the rule changes the benchmark recording probability on
$A,V,V'$ from $5/12$ to $27/64$. Thus the benchmark cost changes from
$1.993$ to $1.997$ bits, while the cost in \eqref{eq:example-thirty}
falls from $2.026$ to $1.945$ bits.

\begin{proposition}\label{prop:scalar}
If $q=\mathbf u$, $(a,d,b)\in\mathcal P$ and $0\le\zeta\le 1/1024$, then
\begin{equation}\label{eq:pure-certified}
 \overline C_\zeta(\mathbf p)+\tfrac1{128}\mathcal I(\mathbf p)
 \le \overline C_\zeta(\mathbf p_{\mathrm b})<\tfrac{1999}{1000}.
\end{equation}
The first inequality is strict unless $\mathbf p=\mathbf p_{\mathrm b}$.
\end{proposition}
Appendix~\ref{sec:pure-verification} proves this by rational arithmetic.

\subsection{A common recovery order for all primes}\label{sec:nearly-uniform}

Since the determinants compare entire tuples, we use one recovery
order for all primes. Abbreviate the costs for a fixed $\zeta$ at
$p_i$ by $C_{D,i},C_{A,i}$. A bound on their average suffices since
\begin{equation}\label{eq:choose-method}
 \min\left\{\sum_i C_{D,i},\sum_i C_{A,i}\right\}
 \le\sum_i\frac{C_{D,i}+C_{A,i}}{2}.
\end{equation}

\Needspace{13\baselineskip}
\begin{proposition}\label{prop:local-policy}
There are absolute constants $e_*,\gamma,\kappa>0$ with the following
property. Let $(Z,Z')$ have the collision distribution on a nonempty
set $\Omega^*\subseteq\Sigma^n$. Put $q_i=\Law(Z_i)$ and suppose
\begin{equation}\label{eq:policy-hypotheses}
 \begin{gathered}
 \max\left\{\frac1n\sum_i\|q_i-\mathbf u\|_1,
       \sum_i\nu_i\|q_i-\mathbf u\|_1\right\}\le e_*,\\
 \ell_A\le\ell_R+e_*W,\qquad \ell_D\le\ell_P+e_*W .
 \end{gathered}
\end{equation}
We can choose a recovery order and recording probabilities such that
\begin{equation}\label{eq:policy-margins}
 \sum_i C_i\le(2-\kappa)n,\qquad
 \E\mass(\ls j)\ge\Theta_j+\gamma W\quad (j=1,2).
\end{equation}
\end{proposition}

\begin{proof}
Fix $\zeta=1/1024$. By \eqref{eq:residual} and \eqref{eq:pure-CD} the
costs are continuous in the masses. As $q\to\mathbf u$, every limit
point of $(a,d,b)$ belongs to $\mathcal P$ by \eqref{eq:law-constraints}.
By compactness and Proposition~\ref{prop:scalar} there exist
$\delta,\kappa>0$ such that $\overline C_\zeta\le2-2\kappa$ whenever
$\|q-\mathbf u\|_1\le\delta$.
By \eqref{eq:policy-hypotheses} at most $ne_*/\delta$ primes violate
this condition. Since all costs are at most $\log 10$, for sufficiently
small $e_*$ inequality~\eqref{eq:choose-method} gives one order of
total cost at most $(2-\kappa)n$.

For method $\mD$, \eqref{eq:mass-sums} and \eqref{eq:omission} with $\theta=1/64$ give after rescaling
\[
 \begin{aligned}
 \E\mass(\ls1)-\Theta_1&\ge\zeta\ell_D,\\
 \E\mass(\ls2)-\Theta_2&\ge\ell_R-(1-\zeta)\frac{63\ell_R+\ell_A}{64}
 \ge\zeta\ell_R-\frac{e_* W}{64}.
 \end{aligned}
\]
By \eqref{eq:law-constraints} and \eqref{eq:policy-hypotheses},
$\min(\ell_A,\ell_D)\ge(1/12-e_*)W$. Hence
$\min(\ell_R,\ell_P)\ge(1/12-2e_*)W$.
Taking $e_*\le\zeta/96$ gives \eqref{eq:policy-margins} with
$\gamma=\zeta/24$. The same bounds hold for method $\mA$ by symmetry.
\end{proof}

\section{Concentration on a subset of positive density}
\label{sec:regularization}

To pass from \eqref{eq:policy-margins} to the recovery conditions
\eqref{eq:cond-size}--\eqref{eq:pure-mark-second-success}, we need
concentration of six factor sizes and two list weights. For example,
\[
 \frac{\log D}{W}=\sum_i\nu_i\ind{Z_i=Z'_i=\sY},\qquad
 \frac{\mass(\ls1)}{W}=\sum_i\nu_i\ind{\ls{1,i}\ne\blank}.
\]
Since the recording probabilities depend on the law after restriction,
we need a single subset on which the variance bound holds for every
choice of these probabilities.
\Needspace{12\baselineskip}
\begin{lemma}\label{lem:concentration-short}
Let $\Sigma$ be an alphabet of size $q$ and let $\Phi$ be a function
on a nonempty set $\Omega\subseteq\Sigma^n$. Fix nonnegative weights
$\nu_i$ with $\sum_i\nu_i=1$. For every $\tau>0$ there is a subset
$\Omega^*\subseteq\Omega$ with $|\Omega^*|\ge 2^{-C_q/\tau^2}|\Omega|$
and the following property. Sample $(Z,Z')$ on $\Omega^*$ as in
Definition~\ref{def:collision} with $\Phi$ in place of $S$.
Conditional on $(Z,Z')$, let the $\omega_i$ be independent with the law
of $\omega_i$ depending only on $(Z_i,Z'_i)$. Then for all real functions
$\phi_i$ with $|\phi_i|\le1$,
\begin{equation}\label{eq:variance-bound}
 \Var\Bigl(\sum_i\nu_i\phi_i(Z_i,Z'_i,\omega_i)\Bigr)
 \le\tau+\sum_i\nu_i^2 .
\end{equation}
Here $C_q$ depends only on the alphabet size $q$.
\end{lemma}

\Needspace{11\baselineskip}
\begin{proof}
Write $\Phi$ for $\Phi(Z)$ and $\xi_i=(Z_i,Z'_i)$. For a function
$f=\sum_i\nu_i\psi_i(\xi_i)$ with $|\psi_i|\le1$, we bound the
variation within and between fibers separately using
\begin{equation}\label{eq:variance-split}
 \Var(f)=\E\Var(f\mid \Phi)+\Var(\E[f\mid \Phi]).
\end{equation}
For each nonempty $U\subseteq\Omega$ let $\Prob_U$ denote the collision
distribution on $U$ with respect to $\Phi$. Put
\[
 \pi_{i,U}(t)=\bigl(\Prob_U(Z_i=s\mid \Phi=t)\bigr)_{s\in\Sigma},
 \qquad Q_i(U)=\E_U[\pi_{i,U}(\Phi)\pi_{i,U}(\Phi)^{\tr}].
\]
Thus $Q_i(U)$ is the joint probability matrix of $\xi_i$.
Its trace $\operatorname{tr}Q_i(U)=\E_U\|\pi_{i,U}(\Phi)\|_2^2$ measures
concentration of the letter laws within fibers. A partition by a
function of $\Phi$ preserves these laws and hence the average trace
weighted by part size. To detect variation of $Q_i$ between parts
we also use its squared Frobenius norm. Put
\[
 \cE(U)=\sum_i\nu_i\left(\operatorname{tr}Q_i(U)+\|Q_i(U)\|_F^2\right).
\]
Both terms in parentheses lie in $[0,1]$. For $\theta>0$ choose
$\Omega^*$ to maximize
\[
 \cE(U)-\theta\log\frac{|\Omega|}{|U|}.
\]
Comparison with $U=\Omega$ gives $|\Omega^*|\ge2^{-2/\theta}|\Omega|$.
Write $\Prob,\E$ for probability and expectation on this maximizing set.
Put $\pi_{i,t}=\pi_{i,\Omega^*}(t)$, $\pi_i=\pi_{i,\Phi}$ and $Q_i=Q_i(\Omega^*)$.

\paragraph{Partition.}
Let $B=B(Z)$ be finite-valued. For each nonempty part
$U_b=\{z\in\Omega^*:B(z)=b\}$ put $Q_i^b=Q_i(U_b)$ and
$\pi_{i,t,b}=\Law(Z_i\mid \Phi=t,B=b)$. We identify a law on
$\Sigma$ with its column vector. The two sampling procedures give
\begin{equation}\label{eq:resample}
 \begin{aligned}
 \Law(\xi_i\mid \Phi=t,B=b)&=\pi_{i,t,b}\otimes\pi_{i,t},\\
 \Law_{U_b}(\xi_i\mid \Phi=t)&=\pi_{i,t,b}\otimes\pi_{i,t,b}.
 \end{aligned}
\end{equation}
In the first line only $Z$ is restricted to $U_b$. In the second
we resample $Z'$ in the restricted fiber. Averaging the second line
over the conditional law of $\Phi$ given $B=b$ yields $Q_i^b$.

Put $\pi_i^B=\pi_{i,\Phi,B}$ and let $Q_i^B$ take the value $Q_i^b$
on $B=b$. Since $\E(\pi_i^B\mid \Phi)=\pi_i$,
\[
 \E Q_i^B=\E[\pi_i^B(\pi_i^B)^{\tr}]=Q_i+\Xi_i,\qquad
 \Xi_i=\E[(\pi_i^B-\pi_i)(\pi_i^B-\pi_i)^{\tr}]\succeq0 .
\]
Since $Q_i\succeq0$, expansion of the squared norm gives
\[
 \E\|Q_i^B\|_F^2-\|Q_i\|_F^2
 =\E\|Q_i^B-Q_i\|_F^2+2\operatorname{tr}(Q_i\Xi_i)
 \ge\E\|Q_i^B-Q_i\|_F^2.
\]
The mean increase in the trace is $\operatorname{tr}\Xi_i=\E\|\pi_i^B-\pi_i\|_2^2$.
By maximality of $\Omega^*$, each nonempty part satisfies
\[
 \cE(U_b)-\cE(\Omega^*)\le\theta\log\frac{|\Omega^*|}{|U_b|}
 =-\theta\log\Prob(B=b).
\]
Averaging over $b$ and combining the preceding bounds gives
\begin{equation}\label{eq:partition-bound}
 \sum_i\nu_i\left(\E\|\pi_i^B-\pi_i\|_2^2+\E\|Q_i^B-Q_i\|_F^2\right)
 \le\E\cE(U_B)-\cE(\Omega^*)\le\theta\Ent(B).
\end{equation}

\paragraph{Variation within fibers.}
Fix $j$ and apply \eqref{eq:partition-bound} with $B=Z_j$.
Since $Z,Z'$ are independent conditional on $\Phi$ under the original law,
\[
 \begin{aligned}
 \Law(\xi_i\mid \Phi=t,\xi_j=(b,b'))&=\pi_{i,t,b}\otimes\pi_{i,t,b'},\\
 \Law(\xi_i\mid \Phi=t)&=\pi_{i,t}\otimes\pi_{i,t}.
 \end{aligned}
\]
The $\ell^1$ distance between two product laws is at most the sum
of the distances between their respective factors. Hence
\[
 \E|\Cov(\psi_i(\xi_i),\psi_j(\xi_j)\mid \Phi)|
 \le 2\E\|\pi_i^{Z_j}-\pi_i\|_1 .
\]
Indeed, condition on $\Phi,\xi_j$ in the identity
\[
 \Cov(\psi_i(\xi_i),\psi_j(\xi_j)\mid \Phi)=
 \E\big[(\psi_i(\xi_i)-\E[\psi_i(\xi_i)\mid \Phi])\psi_j(\xi_j)\mid \Phi\big].
\]
Since $Z_j$ and $Z'_j$ have the same conditional law given $\Phi$, the two
factors contribute equally to the bound. Summing over $i,j$ and applying
Cauchy--Schwarz and \eqref{eq:partition-bound}, we obtain
\[
 \E\Var(f\mid \Phi)\le 2\sum_j\nu_j
 \left(q\sum_i\nu_i\E\|\pi_i^{Z_j}-\pi_i\|_2^2\right)^{1/2}
 \le2\sqrt{q\theta\log q}.
\]

\paragraph{Variation between fibers.}
Let $g=\E(f\mid \Phi)$ and $B=\ind{g\ge\E g}$. Since $B$ is a function of
$\Phi$, we have $\pi_{i,t,b}=\pi_{i,t}$ whenever $(t,b)$ has positive mass.
Thus the laws in \eqref{eq:resample} coincide and $Q_i^b=\Law(\xi_i\mid B=b)$.
It follows that
\[
 \E(g\mid B)-\E g
 =\sum_i\nu_i\langle\psi_i,Q_i^B-Q_i\rangle_F ,
\]
where $\psi_i$ is viewed as a matrix of Frobenius norm at most $q$.
By \eqref{eq:partition-bound} and Cauchy--Schwarz,
$\Var(\E(g\mid B))\le q^2\theta$. Since the sign of $g-\E g$ is
determined by $B$ and $|g|\le1$,
\[
 \Var(g)\le2\E|g-\E g|
 =2\E|\E(g\mid B)-\E g|\le 2q\sqrt\theta .
\]

Finally, let $f$ be the conditional mean of the sum in
\eqref{eq:variance-bound} given $(Z,Z')$. It has the required form.
Since the $\omega_i$ are conditionally independent, the conditional
variance of the sum is at most $\sum_i\nu_i^2$. Adding this to the two
bounds in \eqref{eq:variance-split} proves \eqref{eq:variance-bound} with
$\theta=\tau^2/[4(\sqrt{q\log q}+q)^2]$ and
$C_q=8(\sqrt{q\log q}+q)^2$.
\end{proof}

\section{An exponential bound for large fibers}\label{sec:fibers}

\begin{theorem}\label{thm:sum-fibers}
There are absolute constants $L\ge2$, $c>0$ and $C_0<\infty$ such
that for every squarefree $N>1$ and admissible $\lambda,\mu$,
independent uniform divisors $X,Y$ satisfy
\begin{equation}\label{eq:sum-fiber-tail}
 \Prob\{r(S)\ge L\}\le C_0\,2^{-c/\eta(N)},\qquad
 S=\lambda X+\mu Y.
\end{equation}
\end{theorem}

\begin{proof}
Suppose the assertion fails. For each positive integer $k$ choose a
counterexample with $L=2^k$, $c=1/k$ and $C_0=2$.
Write $\eta=\eta(N)$ for this example and put
\[
 \Omega=\{z:r(S(z))\ge2^k\},\qquad
 \alpha=|\Omega|/4^n>2\cdot2^{-1/(k\eta)} .
\]
Then $1/n\le\eta<1/k$ and $\eta\log(1/\alpha)<1/k$.
All limits below are taken along these examples as $k\to\infty$.

\paragraph{Restriction to a subset.}
Take $\tau=k^{-1/4}$ and apply Lemma~\ref{lem:concentration-short}
directly to $\Omega$ with $\Phi=S$. The resulting set $\Omega^*$ has
$\beta:=|\Omega^*|/|\Omega|\ge 2^{-C_4\sqrt k}$.
For the collision distribution on $\Omega^*$, \eqref{eq:dense-source} gives
\begin{equation}\label{eq:diag-bound}
 \eta D_0=\eta\log(1/(\alpha\beta))\le1/k+C_4\eta\sqrt k=o(1),\qquad
 \Prob(Z=Z')\le2^{-k}/\beta=o(1),
\end{equation}
where $D_0=2n-\Ent(Z)$. Since $\eta=o(1)$, Proposition~\ref{prop:gcd-cost}
gives $\Ent(\side)=o(n)$ and $\E\log\max\{\Gamma,\Gamma'\}=o(W)$.

\paragraph{Marginals and common factors.}
To verify \eqref{eq:policy-hypotheses}, put $q_i=\Law(Z_i)$ and
$e_i=\|q_i-\mathbf u\|_1$. By Pinsker's inequality \cite{Kullback}
in bits and subadditivity, $\sum_i e_i^2\le2\sum_i(2-\Ent(q_i))\le2D_0$.
Since $1/n\le\eta$, Cauchy--Schwarz yields
\begin{equation}\label{eq:pure-marginal-error}
 \max\left\{\frac1n\sum_i e_i,\sum_i\nu_i e_i\right\}
 \le\sqrt{2\eta D_0}=o(1).
\end{equation}
Since $\ind{p_i\mid R}$ depends only on $(Z_i,Z'_i)$,
\eqref{eq:variance-bound} gives $\Var((\log R)/W)\le\tau+\eta$.
By exchangeability and Cauchy--Schwarz,
\[
 \tfrac12\E|\log R-\log R'|\le\E|\log R-\ell_R|\le W\sqrt{\tau+\eta}.
\]
Combining \eqref{eq:compare-AR} with \eqref{eq:diag-bound}, we obtain
\[
 \ell_A-\ell_R\le\E\log\max\{\Gamma,\Gamma'\}
   +W\bigl(\sqrt{\tau+\eta}+\Prob(Z=Z')\bigr)=o(W).
\]
Interchanging $x$ and $y$ gives $\ell_D\le\ell_P+o(W)$.
Thus \eqref{eq:policy-hypotheses} holds for all sufficiently large $k$.

\paragraph{The entropy contradiction.}
Choose the recovery order and probabilities in Proposition~\ref{prop:local-policy}
and put $\varepsilon=\gamma/8$. Divide the six factor logarithms in
\eqref{eq:cond-size} and the two list weights by $W$. Each summand
depends only on the letters and independent recording decisions at its
prime. By \eqref{eq:variance-bound} each of the eight sums has variance
at most $\tau+\eta$. Hence by Chebyshev's inequality all eight lie within
$\varepsilon$ of their means with probability $1-o(1)$. On this event
\eqref{eq:cond-size} holds and \eqref{eq:policy-margins} gives, for $j=1,2$,
\[
 \mass(\ls j)\ge\E\mass(\ls j)-\varepsilon W
 \ge \Theta_j+(\gamma-\varepsilon)W>\Theta_j+3\varepsilon W .
\]
Thus both \eqref{eq:pure-mark-first-success} and
\eqref{eq:pure-mark-second-success} hold with probability $1-o(1)$.
Since $q_{\rm fail}=o(1)$ and $D_0/n\le\eta D_0=o(1)$,
Proposition~\ref{prop:global} yields
\[
 2n-o(n)=\Ent(Z)\le\Ent(Z,Z')\le\Ent(\side)+\sum_i C_i+o(n)
 \le(2-\kappa)n+o(n),
\]
a contradiction.
\end{proof}

\section{The moment bound for arbitrary prime sizes}\label{sec:non_flat_case}

\begin{proposition}\label{prop:tail}
Let $N,\lambda,\mu,S$ and $L$ be as in
Theorem~\ref{thm:sum-fibers}. There are absolute
constants $c_1,C_1>0$ such that for $1\le k\le\lfloor n/2\rfloor$,
\begin{equation}\label{eq:fiber-tail-k}
 \Prob\{r(S)\ge L\,8^k\}\le C_1\,2^{-c_1k}.
\end{equation}
\end{proposition}

\begin{proof}
Let $N_1$ be the product of the $k$ largest prime factors of $N$.
Put $N_2=N/N_1$ and write
\[
 X=aU,\qquad Y=bV,\qquad a,b\mid N_1,\quad U,V\mid N_2.
\]
The four divisors are independent, with $a,b$ uniform on $\D(N_1)$
and $U,V$ uniform on $\D(N_2)$. For fixed $a',b'\mid N_1$ let
\[
 r_{a',b'}(s)=|\{(u,v)\in\D(N_2)^2:\lambda a'u+\mu b'v=s\}|.
\]
For $r(s)>0$ we have $\Prob((a,b)=(a',b')\mid S=s)=r_{a',b'}(s)/r(s)$.
Since $(a,b)$ takes $4^k$ possible values,
\[
 \Prob\{r_{a,b}(s)<8^{-k}r(s)\mid S=s\}
 =\sum_{a',b':\,r_{a',b'}(s)<8^{-k}r(s)}\frac{r_{a',b'}(s)}{r(s)}
 \le4^k8^{-k}.
\]
Averaging over $s$ gives
\begin{equation}\label{eq:reveal}
 \Prob\{r(S)>8^k r_{a,b}(S)\}\le 2^{-k}.
\end{equation}
Thus it suffices to show that $\Prob\{r_{a,b}(S)\ge L\}$ decays
exponentially in $k$.

Put $g=\gcd(a,b)$, $a_0=a/g$ and $b_0=b/g$. The coefficients
$\lambda'=\lambda a_0$ and $\mu'=\mu b_0$ are admissible for $N_2$.
Moreover,
\[
 S/g=\lambda' U+\mu' V,\qquad
 r_{a,b}(S)=r_{N_2;\lambda',\mu'}(S/g).
\]
If $\eta(N_2)\le8/k$, we condition on $(a,b)$ and apply
Theorem~\ref{thm:sum-fibers} to obtain
$\Prob\{r_{a,b}(S)\ge L\mid a,b\}\le C_0\,2^{-ck/8}$.

Now suppose $\eta(N_2)>8/k$. Put $w_*=\max_{p\mid N_2}\log p$.
Since $\eta(N_2)\le w_*/\log N_2$, we have $w_*>8(\log N_2)/k$.
Each prime of $N_1$ divides $a_0b_0$ precisely when it divides exactly one of $a,b$,
an event of probability $1/2$ independently at each prime.
By the Chernoff bound, fewer than $k/4$ such primes divide $a_0b_0$
with probability at most $e^{-k/16}$. Otherwise
\[
 \log(a_0b_0)\ge(k/4)w_*>2\log N_2,
 \qquad \max(\lambda',\mu')>N_2 .
\]
Hence $(U,V)\mapsto\lambda' U+\mu' V$ is injective on $\D(N_2)^2$.
Indeed, if $\lambda'>N_2$, equality of two sums implies $\lambda'\mid V-V'$
since $\gcd(\lambda',\mu')=1$. As $|V-V'|<N_2$, we obtain $V=V'$ and
then $U=U'$. The case $\mu'>N_2$ is symmetric. Thus $r_{a,b}(S)=1$
outside the exceptional event. Combining the two cases with
\eqref{eq:reveal} proves \eqref{eq:fiber-tail-k}.
\end{proof}

\begin{proof}[Proof of Theorem~\ref{thm:shannon}]
Choose $\epsilon_0=\min(1/2,c_1/6)$. Since the sum and the first
divisor determine the second, $r(s)\le2^n$. In particular,
$r(S)<L\,8^{\lfloor n/2\rfloor+1}$. Splitting the expectation at
the successive thresholds $L\,8^k$ and applying \eqref{eq:fiber-tail-k} yields
\begin{align*}
 \E\,r(S)^{\epsilon_0}
 &\le (8L)^{\epsilon_0}
 \left(1+\sum_{k=1}^{\lfloor n/2\rfloor}
 8^{k\epsilon_0}\Prob\{r(S)\ge L\,8^k\}\right)\\
 &\le (8L)^{\epsilon_0}
 \left(1+C_1\sum_{k\ge1}2^{-c_1 k/2}\right).
\end{align*}
The sum in the first line is empty for $n\le1$.
This proves \eqref{eq:moment}. The identities following the statement
of the theorem and Jensen's inequality imply \eqref{eq:all-shannon}.
\end{proof}

\begin{corollary}[Repeated prime factors]\label{cor:nonsquarefree}
Let $N=QM$ with $Q$ squarefree and $\gcd(Q,M)=1$. For independent
uniform divisors $X,Y$ of $N$, put $S=X+Y$ and let $r_N(s)$ count
ordered representations of $s$ in $\D(N)^2$. Then
\[
 \E\,r_N(S)^{\epsilon_0}\le C|\D(M)|^{2\epsilon_0},
 \qquad
 \Ent(X,Y\mid S)\le2\log|\D(M)|+\epsilon_0^{-1}\log C.
\]
\end{corollary}
\begin{proof}
Partition the representations according to the pair $\mathsf h$ of
divisor parts supported on $M$. Thus $r_N(s)=\sum_{\mathsf h}r_{\mathsf h}(s)$
with $m=|\D(M)|^2$ choices of $\mathsf h$. Dividing by the gcd of the
two fixed parts gives admissible coefficients for $Q$. Hence
Theorem~\ref{thm:shannon} gives
$\sum_s r_{\mathsf h}(s)^{1+\epsilon_0}\le C|\D(Q)|^2$ for each
$\mathsf h$. By convexity,
\[
 \sum_s r_N(s)^{1+\epsilon_0}
 \le m^{\epsilon_0}\sum_{\mathsf h}\sum_s
 r_{\mathsf h}(s)^{1+\epsilon_0}
 \le C m^{\epsilon_0}|\D(N)|^2 .
\]
Divide by $|\D(N)|^2$ and apply Jensen's inequality as before.
\end{proof}

\paragraph{Use of generative AI.}
The author used ChatGPT (OpenAI) to help check the argument, write and check the verification program in
Appendix~\ref{sec:pure-verification}.

\clearpage

\appendix

\section{Verification of the local entropy inequality}
\label{sec:pure-verification}

\paragraph{The domain.}
By symmetry in Proposition~\ref{prop:scalar} we may take $a\ge d$.
Write $(a_*,d_*,b_*,e_X^*,e_Y^*)=12(a,d,b,e_X,e_Y)$.
The program uses \texttt{a,d,b,x,y} for these five scaled masses.
Then $\mathbf p=m/12$, where
\[
 e_X^*=3-a_*-b_*,\quad e_Y^*=3-d_*-b_*,\quad
 m=(3,a_*+d_*+2b_*-3,a_*,d_*,b_*,b_*,e_X^*,e_X^*,e_Y^*,e_Y^*).
\]
With $h=a_*-d_*$, the constraints \eqref{eq:domain} become
\[
 0\le h\le2,\qquad 0\le e_X^*\le 1-h/2,\qquad 0\le b_*\le 2-h-e_X^* .
\]
Each section in the $(e_X^*,b_*)$-plane is a dilation of the base $h=0$
by $1-h/2$. In $(a_*,d_*,b_*)$ coordinates the apex and the four vertices
of the base in cyclic order are
\[
 A=(3,1,0),\quad B=(3,3,0),\quad C=(1,1,2),\quad E=(1,1,1),\quad D=(2,2,0).
\]
The diagonal $BE$ gives the tetrahedra $ABCE$ and $ABDE$. We identify
each vertex with its law $m/12$, so $E=\mathbf p_{\mathrm b}$.
\paragraph{Two vertex tests.}
Let $\bar s_\zeta=\Ent-\overline C_\zeta$ be the average saving and
$c=127/128$. By \eqref{eq:info-def}, the first assertion of
\eqref{eq:pure-certified} amounts to showing that
$F_\zeta=c\Ent-\bar s_\zeta$ is uniquely maximized at $E$.

The function $\Res$ in \eqref{eq:residual} is concave since normalized
vectors mix in proportion to their masses. Its derivative in a positive
argument $z$ is $\log(w/z)\ge0$, where $w$ is the sum of the arguments.
The omissions in \eqref{eq:fixed-omissions} are minima of affine functions.
Hence by \eqref{eq:pure-CD}, $\bar s_\zeta$ is concave in $\mathbf p$
and nonincreasing in $\zeta$.

If $E$ is a vertex of a tetrahedron $T$, we check
$\bar s_\zeta(v)>\bar s_\zeta(E)$ at each other vertex $v$. By concavity
this holds on $T\setminus\{E\}$. Since $\Ent(\mathbf p)\le\Ent(E)$,
we obtain $F_\zeta(\mathbf p)<F_\zeta(E)$ there.

Otherwise let $\bar m$ be the mean of the four mass vectors.
Its entries are positive since $T$ is full-dimensional. By nonnegativity
of relative entropy,
\[
 F_\zeta(m/12)\le\frac{c}{12}\sum_j m_j\log(12/\bar m_j)-\bar s_\zeta(m/12).
\]
The right side is convex, so it suffices to check that it is below
$F_\zeta(E)$ at all four vertices. If either test is inconclusive,
we bisect a longest edge in the Euclidean metric on the mass vectors
and test both children.

\paragraph{Rational bounds.}
For positive integers $r,s$ let $B(r)$ be the bit length of $r^M$,
where $M=8192$. Then $B(r)-1\le M\log r<B(r)$, so
\[
 \frac{B(r)-B(s)-1}{M}\le\log(r/s)\le\frac{B(r)-B(s)+1}{M}.
\]
For a lower bound on $\bar s_\zeta$ we take $\zeta=1/1024$ and round
the logarithms down. For an upper bound we take $\zeta=0$ and round
them up. The function \texttt{vertex} divides by $24$ to undo the
scaling and average the two orders. The Python~3 program below prints
\begin{verbatim}
3 46372967/6442450944
291 4234332747/2147483648 1550681/786432
3218273959/1610612736 1999/1000
\end{verbatim}
The first line gives the count for the first test and a lower bound
on the saving gap. The second gives the count for the second test,
the largest upper bound and a lower bound on $F_\zeta(E)$. The last
compares an upper bound on $\overline C_\zeta(E)$ with $1999/1000$.

\clearpage
\begin{lstlisting}[style=verification]
from fractions import Fraction as Q
from functools import lru_cache
from itertools import combinations

M, c = 8192, Q(127,128)
A, B, C, D, E = [tuple(map(Q, p)) for p in
    [(3,1,0), (3,3,0), (1,1,2), (2,2,0), (1,1,1)]]

@lru_cache(None)
def bits(n):
    return (n**M).bit_length()

def log_bound(x, sign):
    return Q(bits(x.numerator) - bits(x.denominator) + sign, M)

def R(sign, *w):
    total = sum(w)
    return sum(x*log_bound(total/x, sign) for x in w if x)

def saving(a, d, b, sign):
    u, y = 3-a, 3-d-b
    v = (a + 63*y + 47*b)/192
    k = Q(1023,1024) if sign < 0 else Q(1)
    z = k*min(u, d/2)
    return (R(sign, 12-d-2*u, z, z) + 2*R(sign, u-b, k*b/8)
            + R(sign, a+d+2*b, k*min(a,v), k*min(y,v), k*min(y,v)))

@lru_cache(None)
def vertex(p, sign=-1):
    a, d, b = p
    t, x, y = a+d+2*b, 3-a-b, 3-d-b
    m = (Q(3), t-3, a, d, b, b, x, x, y, y)
    s = (saving(a,d,b,sign) + saving(d,a,b,sign))/24
    return m, s

mE, sE = vertex(E, 1)
floor = c*R(-1,*mE)/12 - sE
ceiling = R(1,*mE)/12 - vertex(E)[1]

def bound(T):
    data = [vertex(p) for p in T]
    columns = zip(*(m for m, s in data))
    slopes = [c*log_bound(48/sum(col), 1) for col in columns]
    return max(sum(x*y for x,y in zip(m, slopes))/12 - s for m,s in data)

def distance(edge):
    u, v = (vertex(p)[0] for p in edge)
    return sum((x-y)**2 for x,y in zip(u,v))

near, away = [], []
def check(T):
    if E in T:
        gap = min(vertex(p)[1] for p in T if p != E) - sE
        if gap > 0:
            near.append(gap)
            return
    else:
        upper = bound(T)
        if upper < floor:
            away.append(upper)
            return
    p, q = max(combinations(T,2), key=distance)
    mid = tuple((x+y)/2 for x,y in zip(p,q))
    for r in (p,q):
        check(tuple(mid if x == r else x for x in T))

check((A,B,C,E))
check((A,B,D,E))
print(len(near), min(near))
print(len(away), max(away), floor)
print(ceiling, Q(1999,1000))
\end{lstlisting}
\end{document}